\documentclass[11pt,a4paper]{amsart}
\usepackage[T1]{fontenc}
\usepackage{lmodern}
\usepackage{amsmath,amssymb,mathtools}
\usepackage[a4paper,textwidth=154mm,textheight=242mm,centering]{geometry}
\usepackage{microtype}
\usepackage{graphicx}
\usepackage{needspace}
\usepackage{booktabs,tabularx}
\usepackage[section]{placeins}
\usepackage{xcolor}
\definecolor{inkblue}{HTML}{18324B}
\definecolor{linkblue}{HTML}{176680}
\usepackage[colorlinks=true,linkcolor=inkblue,citecolor=linkblue,urlcolor=linkblue]{hyperref}
\hypersetup{pdftitle={The Hardy threshold for Bernoulli phase opening},pdfauthor={Masoud Bayrami},pdfsubject={Elliptic free boundary problems}}
\allowdisplaybreaks[1]
\numberwithin{equation}{section}
\newtheorem{theorem}{Theorem}[section]
\newtheorem{lemma}[theorem]{Lemma}
\newtheorem{proposition}[theorem]{Proposition}
\newcommand{\R}{\mathbb R}
\newcommand{\Sph}{\mathbb S}
\newcommand{\1}{\mathbf 1}
\newcommand{\dd}{\,\mathrm d}
\newcommand{\calQ}{\mathcal Q}
\newcommand{\calB}{\mathcal B}
\newcommand{\calA}{\mathcal A}
\newcommand{\norm}[1]{\left\lVert#1\right\rVert}
\newcommand{\diver}{\operatorname{div}}
\newcommand{\arx}[1]{\href{https://arxiv.org/abs/#1}{arXiv:#1}}
\newcommand{\DOI}[2]{\href{https://doi.org/#1}{#2}}
\title[The Hardy threshold for Bernoulli phase opening]{The Hardy threshold for Bernoulli phase opening}
\author[M. Bayrami]{Masoud Bayrami}
\address{Department of Mathematical Sciences, Sharif University of Technology, Azadi Avenue, Tehran 14588-89694, Iran}
\email{masoud.bayrami1990@sharif.edu}
\date{}
\begin{document}

\begin{abstract}
When do two touching phases separate, and where does the resulting zero phase concentrate? We answer these questions for a three-dimensional Bernoulli energy with an angularly dependent phase cost and planar boundary values. The sharp trace Hardy constant is the exact threshold for separation: the plane is the unique minimizer even at criticality, whereas every supercritical minimizer has a zero phase of positive volume. Just above threshold, the energy gain and the zero-phase volume are comparable to $e^{-3\pi/\kappa}$ and $e^{-3\pi/(2\kappa)}$, respectively, where the spectral frequency $\kappa$ is of the order of the square root of the distance to threshold. The normalized weighted volume extends over exponentially separated radii; in a rescaled logarithmic coordinate its distribution converges in total variation to the density $(2/\pi)\sin^2\tau$ on $[0,\pi]$. Magnifying the innermost scale along subsequences produces nonplanar global minimizers at the critical parameter, with a nonvanishing logarithmic correction at infinity. The proofs connect a hemispherical Robin eigenvalue, a nonlinear calibration and Sobolev slicing, without assuming symmetry or a graphical free boundary.
\end{abstract}
\maketitle

\section{Introduction and main results}\label{sec:intro}

\subsection{Motivation and model}
Bernoulli free-boundary energies express a competition between bulk Dirichlet energy and the cost of occupying a phase. They arise in idealized descriptions of interfaces in fluid mechanics and in shape optimization, and have become central models for the mathematical study of phase boundaries \cite{AC,ACF,CS,FRsurvey}. In the two-phase setting, a natural question is whether the positive and negative phases must touch or can separate by a region in which the state vanishes. The issue is not only the regularity of an interface once it has formed: it is the parameter at which the interface changes its structure, and the scale of that change.

This paper studies a scale-invariant, angularly weighted model in which that question has an explicit answer. The phase cost is smallest on the reference plane and increases away from it. The competing effects are balanced by a sharp trace Hardy inequality. Although the corresponding linear instability is spectral, the appearance and size of a zero phase are nonlinear variational questions. A key feature is that the onset is continuous in volume but exponentially small, not a jump of fixed size. This makes the problem a useful exact test case for threshold phenomena, multiscale concentration and methods of variational comparison. The model is theoretical; no direct engineering or experimental application is asserted.

\begin{figure}[!htbp]
\centering
\includegraphics[width=.84\linewidth]{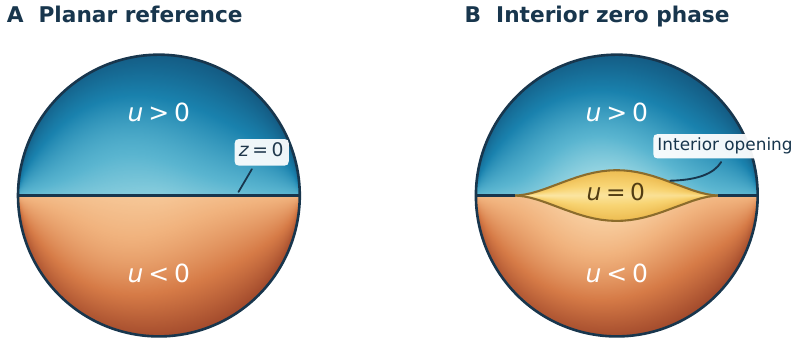}
\caption{Meridian sections of the unit ball: (A) planar reference and (B) an admissible interior opening. The positive-volume part (gold) is compactly contained in the ball; the planar zero set continues as a line outside it. The shading distinguishes phases, not values of $u$. The construction is specified after Lemma~\ref{lem:deformation}; it is not a computed minimizer or a claim about zero-set topology.}\label{fig:phase}
\end{figure}

Let $\Omega\subset\R^3$ be open, with
\begin{equation}\label{eq:domain}
  0<R_-<R_+,\qquad \overline B_{R_-}\subset\Omega,\qquad
  \overline\Omega\subset B_{R_+}.
\end{equation}
All unmarked balls are centered at the origin. In particular, the origin is an interior point of $\Omega$; the two radii are interior and exterior bounds, not the boundaries of an annular domain. No smoothness of $\partial\Omega$ is assumed. Write $X=(x',z)$, $r=|X|$,
$H(X)=z$, and $t(X)=|z|/r$ for $X\ne0$, with $t(0)=0$.
For $\alpha\ge0$ and an open set $D$, define
\begin{equation}\label{eq:J}
 J_\alpha(u;D)=\int_D\left\{\tfrac12|\nabla u|^2+
       \bigl(\tfrac12+\alpha t(X)\bigr)\1_{\{u\ne0\}}\right\}\dd X.
\end{equation}
We minimize $J_\alpha(\cdot;\Omega)$ in $\calA_H(\Omega)=H+H^1_0(\Omega)$.
Positive and negative values pay the same cost.
At $\alpha=0$ the two phases of $H$ meet along the plane $z=0$.
Increasing $\alpha$ rewards a competitor for opening a gap between them,
but moving away from $H$ costs Dirichlet energy. The angular weight makes
this competition identical at every dilation about the origin. The
questions are when opening becomes favorable and on which scales the
new zero phase is distributed. Figure~\ref{fig:phase} illustrates the distinction between touching and separated phases. The variable $t$ is dimensionless, so dilations preserve the competition between the Dirichlet and phase terms when the boundary slope is held fixed.

\subsection{Planar minimality and the size of the zero phase}
For a minimizer $u_\alpha$, put $Z_\alpha=\{u_\alpha=0\}\cap\Omega$ and set
\begin{equation}\label{eq:quantities}
\begin{aligned}
 M_\Omega(\alpha)&=J_\alpha(H;\Omega)-J_\alpha(u_\alpha;\Omega),\\
 I_\alpha&=\int_{Z_\alpha}t\dd X,\qquad
 D_\alpha=\int_{Z_\alpha}t^2\dd X.
\end{aligned}
\end{equation}
The gain $M_\Omega$ is independent of the chosen minimizer. The estimates for
$Z_\alpha$, $I_\alpha$ and $D_\alpha$ hold for every minimizer. To specify the exponential scale,
let $\Sigma=\Sph^2_+$ be the upper unit hemisphere, $E=\partial\Sigma$
its equator, and define
\begin{equation}\label{eq:mu}
 \mu_1(\alpha)=\inf_{f\in H^1(\Sigma)\setminus\{0\}}
 \frac{\int_\Sigma|\nabla_\Sigma f|^2\dd\omega-\alpha\int_E f^2\dd\ell}
      {\int_\Sigma f^2\dd\omega}.
\end{equation}
The corresponding boundary condition is $\partial_\nu f=\alpha f$, with
$\nu$ the outward conormal. The critical parameter and supercritical
frequency are
\begin{equation}\label{eq:kappa}
 \Lambda=2\,\frac{\Gamma(3/4)^2}{\Gamma(1/4)^2},\qquad
 \kappa=\sqrt{-\mu_1(\alpha)-\tfrac14}\quad(\alpha>\Lambda).
\end{equation}
Here $\mu_1(\Lambda)=-1/4$, and $\Lambda\simeq 0.2284732905$. The gamma evaluation and the independent half-space normalization check are given in Section~\ref{sec:spectral}. We write $A\asymp B$ for two-sided bounds by
positive constant multiples of $B$.

\Needspace{7\baselineskip}
\begin{theorem}[Opening threshold and sharp orders]\label{thm:main}
For every $\alpha\ge0$, $J_\alpha$ attains its minimum in $\calA_H(\Omega)$.
For $0\le\alpha\le\Lambda$ the unique minimizer is $H$. For $\alpha>\Lambda$,
$M_\Omega(\alpha)>0$ and every minimizer has $|Z_\alpha|>0$.
As $\alpha\downarrow\Lambda$ from above,
\begin{equation}\label{eq:orders}
\begin{aligned}
 M_\Omega(\alpha)&\asymp e^{-3\pi/\kappa},
 & |Z_\alpha|&\asymp e^{-3\pi/(2\kappa)},\\
 I_\alpha&\asymp \kappa^{-3}e^{-3\pi/\kappa},
 & D_\alpha&\asymp e^{-3\pi/\kappa}.
\end{aligned}
\end{equation}
The constants and the range of small $\kappa$ can be chosen using only $R_-$ and $R_+$.
\end{theorem}
The estimates determine the orders, including the power $\kappa^{-3}$ in $I_\alpha$, but not the exact prefactor of the energy. They show that the geometric volume and its angularly weighted moments detect different scales. In particular the ordinary volume is comparable to the square root of the energy gain on a fixed domain. This is a sharp order statement rather than an asymptotic equality with a specified constant.

\subsection{Where the weighted volume lies}
For $a\in\R$, write $[a]_0^\pi=\max\{0,\min\{\pi,a\}\}$ for clipping to $[0,\pi]$. Define the probability measure and the rescaled radial variable by
\begin{equation}\label{eq:tau}
 \dd\nu_\alpha=I_\alpha^{-1}t\,\1_{Z_\alpha}\dd X,\qquad
 \tau_\alpha(X)=\left[\pi+\kappa\log\frac{|X|}{R_+}\right]_0^\pi .
\end{equation}
We set $\tau_\alpha(0)=0$.
For a finite signed measure $\eta$ on $[0,\pi]$ we use the convention
$\|\eta\|_{\rm TV}=\sup_{|\varphi|\le1}|\int\varphi\dd\eta|$, over bounded
Borel functions. We write $(\tau_\alpha)_\#\nu_\alpha$ for the image measure.
\begin{theorem}[Logarithmic distribution]\label{thm:distribution}
Uniformly over all minimizers, for all sufficiently small $\kappa>0$,
\begin{equation}\label{eq:distributionrate}
 \left\|(\tau_\alpha)_\#\nu_\alpha-
    \frac{2}{\pi}\sin^2\tau\dd\tau\right\|_{\rm TV}\le C\sqrt{\kappa}.
\end{equation}
\end{theorem}
As a consequence, every median radius of the weighted volume satisfies
\[
 \kappa\log(R_+/r_{\rm med})=\frac{\pi}{2}+O(\sqrt\kappa).
\]
The proof of this quantile estimate is given in Section~\ref{sec:consequences}. Convergence without a rate already suffices for its limit. The quantitative bound is a separate strengthening; the critical-profile theorem does not require the total-variation rate. The radius governing the energy is exponentially smaller, as the next theorem makes precise.

\subsection{What the minimizers look like at the inner radius}
A fixed choice of normalization will also specify the amplitudes in the limit.
Set
\begin{equation}\label{eq:scale}
 \theta_\kappa=\arctan(6\kappa),\quad
 L_\kappa=\frac{\pi-\arctan(2\kappa)-\theta_\kappa}{\kappa},\quad
 \rho_\kappa=R_+e^{-L_\kappa},\quad T_\kappa=e^{L_\kappa}.
\end{equation}
In particular $L_\kappa=\pi/\kappa-8+O(\kappa^2)$.
Write $F_\alpha(t)$ for the positive first Robin eigenfunction normalized
by $F_\alpha(0)=1$, where $t=\omega_3$ on $\Sigma$.

\begin{theorem}[Critical limits and their tails]\label{thm:profile}
Let $\alpha_j>\Lambda$ decrease to $\Lambda$, $\rho_j=\rho_{\kappa_j}$, and
extend any corresponding minimizers $u_j$ by $H$ outside $\Omega$. Along
a subsequence,
\begin{equation}\label{eq:strongprofile}
 U_j(X)=\rho_j^{-1}u_j(\rho_j X)\longrightarrow U_*
                 \quad\text{strongly in } H^1_{\rm loc}(\R^3).
\end{equation}
The indicators of the zero sets and of their complements converge in
$L^1_{\rm loc}$ to the corresponding indicators for $U_*$. The limit is nonplanar, minimizes
$J_\Lambda$ against every compactly supported $H^1$ perturbation, and satisfies
\begin{equation}\label{eq:corepositive}
 \int_{B_1\cap\{U_*=0\}}t\dd X\ge c>0.
\end{equation}
There are $B_+,B_-\ge0$, with $B_+^2+B_-^2>0$, such that, setting
\[
 \calB(\omega)=
 \begin{cases}
 B_+ F_\Lambda(\omega_3), & \omega_3>0,\\
 -B_- F_\Lambda(-\omega_3),& \omega_3<0,
 \end{cases}
\]
we have
\begin{equation}\label{eq:tail}
 \norm{r^{1/2}\bigl(r\omega_3-U_*(r\omega)\bigr)
           -(\log r)\calB(\omega)}_{L^2(\Sph^2)}
             =o\bigl(\sqrt{\log r}\bigr)\qquad(r\to\infty).
\end{equation}
Along the same subsequence the weighted mass satisfies
\begin{equation}\label{eq:coefI}
 \lim_{j\to\infty}\kappa_j^3\rho_j^{-3}I_{\alpha_j}
      =\tfrac{\pi^2}{2}(B_+^2+B_-^2).
\end{equation}
\end{theorem}
Spherical traces in \eqref{eq:tail} use the continuous radial
$L^2(\Sph^2)$ representative. The limiting shape of the probability law
in Theorem~\ref{thm:distribution} is independent of the subsequence.
The convergence in Theorem~\ref{thm:profile}, including the mass identity \eqref{eq:coefI}, is subsequential. No uniqueness of $U_*$ for this normalization, nor independence of $B_+^2+B_-^2$ from the chosen subsequence, is established. In contrast, the normalized probability law holds for the entire family of minimizers. The global minimization statement allows compact perturbations of $U_*$. Bounded-domain uniqueness in Theorem~\ref{thm:main} instead prescribes the values of $H$ on the boundary. There is no contradiction: by \eqref{eq:tail} and $\calB\ne0$, the global profile differs from $H$ arbitrarily far away. In fact,
\[
 \|r^{1/2}(H-U_*)(r\,\cdot)\|_{L^2(\Sph^2)}
       =(\log r)\|\calB\|_2+o(\sqrt{\log r}),
\]
so its difference from $H$ cannot have compact support. The admissible comparison classes in the two theorems are genuinely different.

\subsection{Relation to previous work}
The one-phase variational theory began with Alt and Caffarelli \cite{AC}; Alt, Caffarelli and Friedman established its two-phase counterpart \cite{ACF}. The monograph \cite{CS} develops the geometric viewpoint. For constant phase costs, De
Philippis, Spolaor and Velichkov proved regularity near two-phase points
\cite{DPSV} and analyzed branching under a symmetry condition in the
plane \cite{QCD}. David, Engelstein, Smit Vega Garcia and Toro constructed
minimizers with an open zero set in the interior and branch points on its boundary \cite{DEST}. Ferreri, Spolaor and
Velichkov proved local finiteness of the planar branching set for
constant coefficients \cite{FSV}. Related work treats two-phase
$p$-Laplace regularity and global solutions \cite{BFreg,BFglobal} and
branching in vectorial multiphase minimization \cite{SV}. Here opening
means the appearance of a set of positive three-dimensional measure
as a parameter varies. The parameter threshold and the distribution of this volume distinguish the present question.

The literature on spatially varying coefficients includes almost-minimizer
regularity \cite{DESTvar}, contact with a fixed boundary \cite{MS},
one-phase interface weights \cite{FV}, and unbounded or degenerate weights
\cite{ZZ}. Abedin and Feldman study large-scale regularity for two-phase
minimizers in periodic media \cite{AbF}. In \eqref{eq:J} the coefficient
is bounded above and below by positive constants, yet its oscillation
at the origin persists under every dilation. A finite critical parameter also occurs in the interior Bernoulli problem. Daners and Kawohl study a domain-dependent threshold for variational solutions \cite{DK}. Djit\'e and Seck study the distinct classical Bernoulli constant for planar domains \cite{DS}. Other parameter limits include
the exterior half-Laplacian problem of Jarohs, Kulczycki and Salani
\cite{JKS} and Siclari's large-parameter expansion for the one-phase
problem with positive boundary data \cite{Siclari}. Marcon and Teymurazyan treat free-boundary regularity and geometry for fractional diffusion \cite{MT}.

The value of $\Lambda$ belongs to the classical trace Hardy (Kato)
inequality. Herbst's fractional Hardy inequality \cite{Herbst}, the fractional Schr\"odinger formulation \cite{FLS}, and the half-space formulation of Alvino, Volpicelli and Ferone \cite{AFV} give the sharp constant; the harmonic extension interpretation is described in \cite{CSext}. Ground-state representations in \cite{FS,AFV} provide a useful linear antecedent for completing the square with the logarithmic derivative of a positive solution. The additional ingredient here is the nonlinear remainder on the zero set, which yields strictness even at the sharp constant. Related Hardy inequalities include critical cylindrical identities \cite{RSY} and stability estimates for weighted interpolation \cite{LL}. Fall and Felli use a hemispherical eigenproblem to describe
asymptotics for fractional equations with a Hardy potential \cite{FF}.
Hassell and Marshall obtain geometric eigenvalue scales for supercritical
inverse-square Schr\"odinger operators \cite{HM}. In their three-dimensional
single-supercritical-mode result, the eigenvalue ratio tends to
$e^{-2\pi/\kappa}$ in the corresponding frequency notation. Here the
same logarithmic half-period $\pi/\kappa$ selects a spatial scale
$e^{-\pi/\kappa}$. Its cube is the scale of the nonlinear energy gain.

There is also a free-boundary precedent for using a spherical eigenmode
to study stability and behavior at infinity. For the classical one-phase
problem see the cone stability arguments in \cite{CJK,JS}, the spectral
estimates in \cite{FTW}, and the overview \cite{FRsurvey}. De Silva,
Jerison and Shahgholian constructed global one-phase minimizers on either
side of a minimizing cone and analyzed their asymptotics, including the logarithmic comparison mode at a repeated indicial root \cite[Eq.~(1.5)]{DJS}.
Recent results concern rigidity at infinity under spectral hypotheses
\cite{ERZ}, graphical control near strongly integrable minimizing cones
\cite{Jeong}, and rigidity for stable classical solutions in dimension
three \cite{B3}. Equation~\eqref{eq:tail} concerns global minimizers for
the angular cost in \eqref{eq:J}. It gives a nonvanishing logarithmic
amplitude and relates it to the weighted mass of the zero sets of bounded-domain minimizers.

The contribution here is to pass from the trace inequality to the full
nonlinear minimum and then to recover the zero-phase distribution. On
the nonzero set the relative energy controls $\nabla(H-u)$, whereas on
the zero set $H-u=z$. Completing a square separately in the two
half-spaces produces a positive remainder on that zero set. Above
threshold a matching opening deformation gives the energy scale.
Integration along meridians then turns the first radial mode into a
law for the weighted volume. These arguments apply to arbitrary
admissible Sobolev competitors at the calibration step and impose no
symmetry or graph assumption on the minimizers.

\subsection{Notation at a glance}
The physical radius and the radius after magnification are denoted by $r$ in their respective coordinate systems. The following table specifies the change of variables used from Section~\ref{sec:transport} onward.
\begin{center}
\small
\renewcommand{\arraystretch}{1.13}
\begin{tabularx}{.98\linewidth}{@{}lX@{}}
\toprule
Symbol & Meaning \\
\midrule
$X=(x',z),\ r=|X|,\ \omega=X/r$ & Cartesian position, radius and unit direction in the current spatial coordinates. \\
$t=|\omega_3|$ & Absolute vertical direction cosine (angular weight). \\
$Z_\alpha,\ M_\Omega,\ I_\alpha,\ D_\alpha$ & Zero set, energy gain, first and second weighted moments in the original domain. \\
$\rho=\rho_\kappa,\ T=R_+/\rho,\ L=\log T$ & Inner length, magnified outer radius and logarithmic interval length. \\
$X_{\rm phys}=\rho X,\ s=\log |X|$ & After magnification, $r=|X|=|X_{\rm phys}|/\rho$ and $0<s<L$ on the working annulus. \\
$\widehat Z,\widehat P,\ w_\kappa$ & Magnified zero and nonzero sets and planar displacement $H-U_\kappa$. \\
$Y_\kappa,V_\kappa,p^\pm,P^\pm$ & Radial and signed angular amplitudes, defined in Sections~\ref{sec:transport}--\ref{sec:slicing}. \\
$\tau_\alpha,\ \kappa$ & Clipped physical logarithmic coordinate and spectral frequency. \\
\bottomrule
\end{tabularx}
\end{center}

\subsection{Organization}
Section~\ref{sec:spectral} gives the spectral normalization.
Sections~\ref{sec:calibration} and~\ref{sec:energy} prove endpoint
minimality and the two-sided bounds for the energy and first weighted
moment. Section~\ref{sec:transport} obtains the core estimates, compactness
and angular profile. Section~\ref{sec:slicing} identifies the profile
amplitudes and proves the volume and distribution laws.
Section~\ref{sec:consequences} gives consequences and open questions.

\section{The Robin ground state and the trace Hardy inequality}\label{sec:spectral}

\begin{lemma}[The spectral parameter]\label{lem:spectral}
The eigenvalue $\mu_1(\alpha)$ is simple, continuous and strictly decreasing
on $[0,\infty)$. Its positive eigenfunction is invariant under rotations
about the $z$-axis and may be normalized by $F_\alpha(0)=1$. For $\alpha=0$
it is constant. For $\alpha>0$ it satisfies $F_\alpha'(t)<0$ for $0\le t<1$.
At $\alpha=\Lambda$ one has $\mu_1=-1/4$. For $\alpha\ge\Lambda$, take
$\kappa=0$ at the endpoint. Then
\begin{align}
 \alpha(\kappa)&=2\frac{|\Gamma(3/4+i\kappa/2)|^2}
                         {|\Gamma(1/4+i\kappa/2)|^2},\label{eq:gamma}\\
 \alpha(\kappa)&=\Lambda+4\Lambda G\,\kappa^2+O(\kappa^4),
 & \alpha'(\kappa)&=8\Lambda G\,\kappa+O(\kappa^3),\label{eq:expansion}
\end{align}
where $G=\sum_{m\ge0}(-1)^m/(2m+1)^2$. As $\kappa\to0$, $F_\alpha\to
F_\Lambda$ in $C^1[0,1]$ and $\inf_{[0,1]}F_\alpha$ stays positive.
\end{lemma}
\begin{proof}
The trace estimate
$\|f\|_{L^2(E)}^2\le\varepsilon\|\nabla_\Sigma f\|_2^2+
C_\varepsilon\|f\|_2^2$ gives coercivity after a constant shift.
Compactness in $L^2(\Sigma)$ and compactness of the trace in $L^2(E)$
give a first eigenfunction. Its absolute value also minimizes. Elliptic
regularity, the strong maximum principle and the boundary point lemma
give a smooth positive eigenfunction $F$ up to $E$ (a zero on $E$
would also have zero normal derivative). Testing its weak equation
with $f^2/F$ for smooth $f$, and then using density, gives
\[
 \int_\Sigma|\nabla_\Sigma f|^2-\alpha\int_E f^2-\mu_1\int_\Sigma f^2
       =\int_\Sigma F^2|\nabla_\Sigma(f/F)|^2.
\]
Thus the eigenspace is one-dimensional. Rotations preserve the positive
$L^2$-normalized eigenfunction, whose equatorial trace is consequently
constant. Testing at a larger $\alpha$ with the ground state at a smaller
one gives strict decrease. The trace estimate bounds the traces of
$L^2$-normalized minimizers on every compact parameter interval, which
gives local Lipschitz continuity by the same comparison.

For a rotationally invariant state the equation reads
\begin{equation}\label{eq:angular}
 \bigl((1-t^2)F'(t)\bigr)'+\mu_1F(t)=0,\qquad -F'(0)=\alpha F(0).
\end{equation}
Smoothness at the pole gives zero flux there, so
$(1-t^2)F'(t)=\mu_1\int_t^1F(q)\dd q$. The Neumann ground state is
constant and $\mu_1(0)=0$. This proves the asserted sign for $\alpha>0$.

For $\mu=-1/4-\kappa^2$, put $\xi=-1/2+i\kappa$. The solution regular
at the pole is the Ferrers function
\[
 \mathsf P_\xi(t)={}_2F_1(1/2-i\kappa,1/2+i\kappa;1;(1-t)/2).
\]
Its series has positive coefficients for real $\kappa$. Its value and
derivative at zero are \cite[\S\S14.3(i), 14.5(i)]{DLMF}
\[
 \mathsf P_\xi(0)=\frac{\sqrt\pi}{\Gamma(1+\xi/2)\Gamma((1-\xi)/2)},
 \qquad
 \mathsf P_\xi'(0)=-\frac{2\sqrt\pi}{\Gamma((1+\xi)/2)\Gamma(-\xi/2)}.
\]
Substitution into $-\mathsf P'_\xi(0)/\mathsf P_\xi(0)$ gives
\eqref{eq:gamma}. At $\kappa=0$ the parameter is $\Lambda$ and the
positive state is the first eigenfunction. Strict decrease now justifies
\eqref{eq:kappa} for every $\alpha>\Lambda$. Conversely its eigenfunction
must be the normalized regular solution. The series and its first
$t$-derivative converge uniformly for $0\le (1-t)/2\le1/2$ and $\kappa$
in a neighborhood of zero. This yields the stated $C^1$ convergence.

\paragraph{Expansion at the threshold.}
Write $\psi_1=(\log\Gamma)''$ (the trigamma function) and $y=\kappa/2$. Taylor expansion of the analytic logarithm at a positive real argument gives
\[
 \log\Gamma(x\pm iy)=\log\Gamma(x)\pm iy\psi(x)
       -\tfrac12y^2\psi_1(x)\mp\tfrac{i}{6}y^3\psi_1'(x)+O(y^4),
 \qquad \psi=(\log\Gamma)'.
\]
Adding the conjugate expansions cancels the odd terms and gives
$\log|\Gamma(x+iy)|^2=2\log\Gamma(x)-y^2\psi_1(x)+O(y^4)$.
The convergent series $\psi_1(x)=\sum_{m\ge0}(m+x)^{-2}$ then yields
\[
 \psi_1(1/4)-\psi_1(3/4)
 =16\sum_{m\ge0}\bigl((4m+1)^{-2}-(4m+3)^{-2}\bigr)=16G .
\]
Subtracting the two Taylor expansions in \eqref{eq:gamma} gives
\[
 \log(\alpha/\Lambda)=\tfrac{\kappa^2}{4}
    \bigl(\psi_1(1/4)-\psi_1(3/4)\bigr)+O(\kappa^4)
    =4G\kappa^2+O(\kappa^4).
\]
Exponentiation and
analyticity in $\kappa^2$ give both expansions. There is also a direct
check of the normalization. Test the equations for $F_\alpha$ and
$F_\Lambda$ against one another and subtract. Their traces are both one,
so
\begin{equation}\label{eq:normalcheck}
 2\pi(\alpha-\Lambda)=\kappa^2\int_\Sigma F_\alpha F_\Lambda\dd\omega,\qquad
 \frac{1}{2\pi}\int_\Sigma F_\Lambda^2\dd\omega=4\Lambda G.
\end{equation}
The second equality follows by taking the limit in the first.
\end{proof}

\begin{figure}[!htbp]
\centering
\includegraphics[width=.93\linewidth]{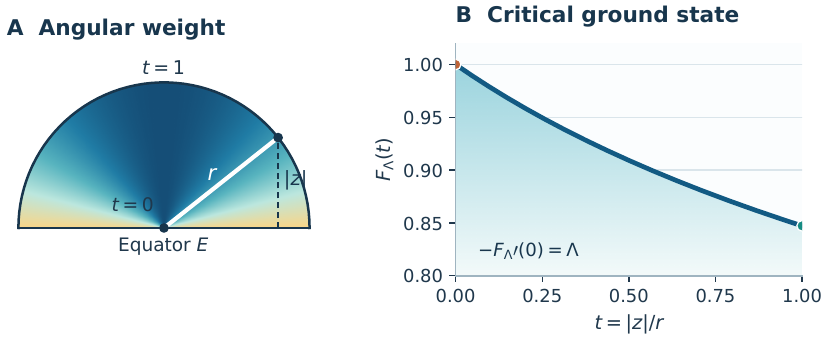}
\caption{(A) Meridian section of the upper hemisphere, with the angular weight increasing from the equator to the pole. (B) The positive critical Robin ground state, normalized at the equator. The curve is evaluated from the explicit hypergeometric formula.}\label{fig:angular}
\end{figure}

\paragraph{Independent normalization check.}
For a trace $f$ on $\R^2$, its harmonic extension $v$ to $\R^3_+$ has, with the unitary Fourier transform in $x'$,
\[
 \widehat v(\xi,z)=e^{-z|\xi|}\widehat f(\xi),\qquad
 \int_{\R^3_+}|\nabla v|^2\dd X=\int_{\R^2}|\xi|\,|\widehat f(\xi)|^2\dd\xi .
\]
Indeed the normal and tangential derivative contributions each integrate to $|\xi|/2$. The sharp fractional Hardy inequality in boundary dimension $d$ for the multiplier $|\xi|^{2\sigma}$ has constant
\[
 C_{d,\sigma}=2^{2\sigma}
 \frac{\Gamma((d+2\sigma)/4)^2}{\Gamma((d-2\sigma)/4)^2}
 \qquad(0<\sigma<d/2),
\]
see \cite{Herbst,FLS,AFV}. Substitution of $(d,\sigma)=(2,1/2)$ gives $C_{2,1/2}=\Lambda$ exactly. The harmonic extension minimizes the bulk Dirichlet energy among extensions with the same trace; hence this is also the half-space trace constant. This check uses one half-space with no factor of two from reflection. The three-dimensional boundary-value problem has a two-dimensional trace; using the fractional Hardy constant in boundary dimension three would give a different value. In Figure~\ref{fig:angular}, the angular ground state is plotted directly from the hypergeometric formula.

Define the half-space form on compactly supported functions by
\[
 \calQ_\alpha(v)=\int_{\R^3_+}|\nabla v|^2\dd X-
      \alpha\int_{\R^2}\frac{|v(x',0)|^2}{|x'|}\dd x'.
\]
Here and below values on codimension-one surfaces are Sobolev traces.

\begin{lemma}[Logarithmic coordinates]\label{lem:cylform}
For $v$ smooth and compactly supported on the closed half-space, let
$s=\log r$ and $Y(s,\omega)=r^{1/2}v(r\omega)$. Then
\begin{equation}\label{eq:cylform}
 \calQ_\alpha(v)=\int_\R\left\{
 \int_\Sigma\bigl(|Y_s|^2+|\nabla_\Sigma Y|^2+\tfrac14Y^2\bigr)\dd\omega
             -\alpha\int_E Y^2\dd\ell\right\}\dd s .
\end{equation}
In particular $\calQ_\Lambda\ge0$ on compactly supported $H^1$ functions
on the half-space, and $\Lambda$ is sharp. Equivalently, the sharp trace Hardy--Kato inequality is
\begin{equation}\label{eq:tracehardy}
 \Lambda\int_{\R^2}\frac{|v(x',0)|^2}{|x'|}\dd x'
             \le \int_{\R^3_+}|\nabla v|^2\dd X.
\end{equation}
In particular $\calQ_\alpha(v)\ge0$ for $0\le\alpha\le\Lambda$.
\end{lemma}
\begin{proof}
The radial and tangential derivatives of $v$ are $r^{-3/2}(Y_s-Y/2)$
and $r^{-3/2}\nabla_\Sigma Y$. The volume element is $r^3\dd s\dd\omega$.
On the plane $\dd x'/|x'|=\dd r\dd\ell$, giving the trace term above.
The mixed term integrates to zero since $Y=O(e^{s/2})$ at $-\infty$
and vanishes at $+\infty$. The angular form at $\Lambda$ is at least
$-\|Y\|_2^2/4$. Approximation extends the inequality to compactly
supported $H^1$ functions: the traces of smooth approximants are
Cauchy in the weighted norm and agree with the usual trace away from
$x'=0$. To see sharpness, take $Y=F_\Lambda\sin(\pi s/L)$ on $(0,L)$
and zero outside. Formula~\eqref{eq:cylform} extends to this annular
$H^1$ test by density. Its form value is $\|F_\Lambda\|_2^2\pi^2/(2L)$
and its squared weighted trace norm is $\pi L$. Let $L\to\infty$.
\end{proof}

Inequality~\eqref{eq:tracehardy} is precisely the $n=3$ half-space Kato inequality (see \cite[Eq.~(3)]{AFV}); its constant is the same one obtained by the Fourier calculation above. The proof of Lemma~\ref{lem:cylform} also shows why the borderline radial exponent is $-1/2$.

\section{A nonlinear calibration at the threshold}\label{sec:calibration}

\begin{lemma}[Existence and relative energy]\label{lem:relative}
A minimizer exists for every $\alpha\ge0$. If $u\in\calA_H(\Omega)$,
$w=H-u$, $P=\{u\ne0\}$ and $Z=\{u=0\}$, then
\begin{equation}\label{eq:relative}
 J_\alpha(u;\Omega)-J_\alpha(H;\Omega)
   =\tfrac12\int_{P\cap\Omega}|\nabla w|^2\dd X
           -\alpha\int_{Z\cap\Omega}t\dd X .
\end{equation}
\end{lemma}
\begin{proof}
A minimizing sequence has bounded gradients. Its differences from $H$
belong to $H^1_0(\Omega)$ and extend by zero to $H^1_0(B_{R_+})$.
Poincar\'e's inequality and compactness on the ball give a weakly
convergent $H^1(\Omega)$ subsequence converging also almost everywhere.
The affine class is weakly closed. The phase integrand is nonnegative
and lower semicontinuous in $u$ at each fixed $X$, so Fatou's lemma and
weak lower semicontinuity of the gradient term give existence.
For the identity, $\int_\Omega\partial_z w=0$ by density in $H^1_0$.
Expansion of $|\nabla u|^2=|e_3-\nabla w|^2$ gives the full Dirichlet
term of $w$ minus $\int_Z(1/2+\alpha t)$. Locality of weak derivatives
gives $\nabla u=0$ a.e.\ on $Z$. There $w=z$ and $|\nabla w|^2=1$,
which cancels the constant part of the phase cost.
\end{proof}
Henceforth extend $w$ by zero and $u$ by $H$ outside $\Omega$. This extension requires no Lipschitz assumption on $\partial\Omega$: by the definition of $H^1_0(\Omega)$, approximate $w$ by $C_c^\infty(\Omega)$ in $H^1(\Omega)$ and extend the approximants by zero. Their extensions converge in $H^1(\R^3)$ to the zero extension of $w$, supported in $\overline\Omega$. In particular its restriction to $B_{R_+}$ is in $H^1_0(B_{R_+})$.
The extended zero set outside $\Omega$ has zero volume. All phase sets
are understood up to Lebesgue null sets.

\subsection{The field and the square identity}
Fix $\alpha\ge\Lambda$. In an annulus let $s=\log r$ (or any translate)
and let $g(s)>0$ satisfy $g''+\kappa^2g=0$. On both open half-annuli put
\begin{equation}\label{eq:field}
 h=r^{-1/2}g(s)F_\alpha(t),\qquad A=-\nabla\log h,\qquad
 b=\tfrac12-g'/g,\qquad t=|\omega_3|.
\end{equation}
Separation of variables gives $\Delta h=0$ on each side.
The radial and one-sided normal components satisfy
\begin{equation}\label{eq:flux}
 \diver A=|A|^2\quad(z\ne0),\qquad
 A\cdot e_r=b/r,\qquad A_3(x',0^\pm)=\pm\alpha/|x'|.
\end{equation}

\begin{lemma}[Remainder on the zero set]\label{lem:angular}
On either half-annulus,
\begin{equation}\label{eq:angularineq}
 2zA_3+z^2|A|^2-2\alpha t
       \ge\bigl(2b+b^2-\tfrac12-2\kappa^2\bigr)t^2.
\end{equation}
For $g=1$ at criticality the coefficient is $3/4$. For
$1/3\le b\le1$ it is at least $5/18-2\kappa^2$.
\end{lemma}
\begin{proof}
On the upper side put $q=-F_\alpha'/F_\alpha$ and
$S=(1-t^2)q$. Equation~\eqref{eq:angular} gives
$S'=(1-t^2)q^2-(1/4+\kappa^2)$ and $S(0)=\alpha$. Thus
$S(t)\ge\alpha-(1/4+\kappa^2)t$. Since
$\nabla_\Sigma t=e_3-te_r$, the two components needed here are
\[
 rA_3=bt+S,\qquad r^2|A|^2=b^2+(1-t^2)q^2 .
\]
More explicitly, integration of the equation for $S$ gives
\[
 S(t)-\alpha=-\bigl(\tfrac14+\kappa^2\bigr)t
                    +\int_0^t(1-q_0^2)q(q_0)^2\dd q_0 .
\]
Consequently the remainder has the exact decomposition
\begin{align*}
 2zA_3+z^2|A|^2-2\alpha t
 &=\bigl(2b+b^2-\tfrac12-2\kappa^2\bigr)t^2\\
 &\quad+2t\int_0^t(1-q_0^2)q(q_0)^2\dd q_0
       +t^2(1-t^2)q(t)^2 .
\end{align*}
The last two terms are nonnegative. At criticality with $b=1/2$ the first coefficient is $3/4$, so the remainder vanishes precisely at $t=0$ (away from the origin). Reflection preserves both $zA_3$ and $z^2|A|^2$ on the lower side.
\end{proof}

\begin{lemma}[Annular identity]\label{lem:square}
Let $\mathcal D=\{a<r<d\}$, where $h$ is positive and smooth up to the
boundary of each closed half-annulus, and let $u\in H^1(\mathcal D)$.
Write $b_a,b_d$ for the values of $b$ on the respective spheres. Then
\begin{align}
 &\tfrac12\int_{P\cap\mathcal D}|\nabla w|^2-\alpha\int_{Z\cap\mathcal D}t
 =\tfrac12\int_{P\cap\mathcal D}|\nabla w+Aw|^2
      +\alpha\int_{\mathcal D\cap\{z=0\}}\frac{w^2}{|x'|}\dd x' \notag\\
 &\quad+\tfrac12\int_{Z\cap\mathcal D}
       (2zA_3+z^2|A|^2-2\alpha t)
      +\frac{b_a}{2a}\int_{\partial B_a}w^2\dd S
      -\frac{b_d}{2d}\int_{\partial B_d}w^2\dd S . \label{eq:annular}
\end{align}
Unmarked volume integrals use $\dd X$.
\end{lemma}
\begin{proof}
On each side of the plane,
$|\nabla w|^2=|\nabla w+Aw|^2-\diver(w^2A)$ by \eqref{eq:flux}.
Integrate on $P$ by writing the divergence integral there as its
integral on $\mathcal D$ minus its integral on $Z$. On $Z$ it equals
$2zA_3+z^2|A|^2$ a.e. Each half-annulus is Lipschitz, regardless of the boundary of $\Omega$. On it, $w^2\in W^{1,1}$ with weak gradient $2w\nabla w\in L^1$; multiplication by the smooth bounded field $A$ preserves $W^{1,1}$. The trace of $w^2$ is the square of the $H^1$ trace of $w$, by smooth approximation and Cauchy--Schwarz in the boundary $L^2$ norm. Apply the divergence theorem to the $W^{1,1}$
field $w^2A$ on each half-annulus. The outward equatorial flux on each
side is $-\alpha w^2/|x'|$, with the same trace $w$ from the two sides.
The inner and outer normal components of $A$ are $-b_a/a$ and $b_d/d$.
Multiplication by $-1/2$ gives exactly \eqref{eq:annular}. The only
surfaces used in this integration are smooth pieces of the half-annuli.
\end{proof}

\begin{lemma}[Strict critical calibration and equality]\label{prop:stable}
Let $A_c$ be the field for $\alpha=\Lambda$, $g=1$. For
$0\le\alpha\le\Lambda$ and every admissible $u$,
\begin{align}
 J_\alpha(u)-J_\alpha(H)\ \ge{}&
 \tfrac12\int_P|\nabla w+A_cw|^2+
 \Lambda\int_{\R^2}\frac{w(x',0)^2}{|x'|}\dd x' \notag\\
 &+(\Lambda-\alpha)\int_Z t+\tfrac38\int_Z t^2 .
 \label{eq:criticalcal}
\end{align}
Equality of the energies holds if and only if $u=H$ a.e.; in particular the statement is strict at the endpoint for every nontrivial competitor.
\end{lemma}
\begin{proof}
Here $|A_c|\le C/r$ and $|\diver A_c|\le C/r^2$ off the plane. The usual
three-dimensional Hardy inequality
$\int w^2/r^2\le4\int|\nabla w|^2$ follows by integrating
$\diver(X/r^2)=1/r^2$ against $w^2$ and using density. Therefore
$A_cw\in L^2$ and the one-sided divergences of $w^2A_c$ are integrable. The trace term needs no pointwise vanishing or decay assumption near $x'=0$. Indeed the restriction of the compactly supported zero extension of $w$ to $\R^3_+$ is in $H^1(\R^3_+)$; applying \eqref{eq:tracehardy} gives
\[
 \int_{\R^2}\frac{|\operatorname{Tr} w(x')|^2}{|x'|}\dd x'
      \le \Lambda^{-1}\int_{\R^3_+}|\nabla w|^2\dd X<\infty.
\]
The two half-space traces coincide since $w\in H^1(\R^3)$.
For clarity, let $\eta_a$ be a smooth radial cutoff equal to zero on $B_a$ and one outside $B_{2a}$, with $|\nabla\eta_a|\le C/a$. On either half-space use the square identity integrated against $\eta_a$. Integrate the divergence on the whole half-space and subtract its restriction to $Z$; no boundary of $Z$ is used. The term from differentiating $\eta_a$ is bounded in absolute value by
\[
 C\int_{a<r<2a}\frac{w^2}{r^2}\dd X\longrightarrow0 .
\]
The equatorial flux from each side is $-\Lambda\eta_a w^2/|x'|$. These traces converge in the integrals by Lemma~\ref{lem:cylform} and dominated convergence. The outer flux vanishes because the zero extension of $w$ has compact support. All volume terms pass to the limit: the square is integrable by Hardy's inequality, and on $Z$ the remainder is bounded since $w=z$ there and $r|A_c|\le C$. Applying Lemma~\ref{lem:angular} and then using \eqref{eq:relative} for $\alpha<\Lambda$ proves \eqref{eq:criticalcal}.

Every term on the right of \eqref{eq:criticalcal} is nonnegative. If the energies coincide, then $\int_Zt^2=0$. Since $t>0$ off the plane and the plane has three-dimensional measure zero, this forces $|Z|=0$. Equation~\eqref{eq:relative} now implies
\[
 0=\frac12\int_\Omega|\nabla w|^2\dd X.
\]
The zero extension of $w\in H^1_0(\Omega)$ belongs to $H^1_0(B_{R_+})$; Poincar\'e's inequality gives $w=0$. Conversely $u=H$ has equality. In particular no nonzero Hardy extremal is being assumed to exist. The strict positive remainder on a positive-volume zero set is what removes the possible equality case of the linear trace inequality.
\end{proof}

The critical field can still be inserted in the relative energy for $\alpha>\Lambda$, but then $(\Lambda-\alpha)\int_Zt$ is negative. The positive $t^2$ remainder does not absorb it uniformly for small $t$. Nor is there a positive radial solution of $g''+\kappa^2g=0$ over a logarithmic interval of length at least $\pi/\kappa$. The matching competitors in the next section show that this failure of the critical comparison is a genuine loss of minimality, not merely a limitation of the proof.

\section{The energy gain above threshold}\label{sec:energy}

\subsection{An upper bound from a finite annulus}
We first derive the phase shifts in \eqref{eq:scale}. A positive radial mode satisfies $g''+\kappa^2g=0$. Up to a positive factor it is a sine of phase $\theta+\kappa s$, and $b=1/2-g'/g$. We choose $b(0)=1/3$ and $b(L)=1$ so that the inner flux and the zero-set coefficient are uniformly positive. These two equations are
\[
 \kappa\cot\theta=\tfrac16,\qquad
 \kappa\cot(\theta+\kappa L)=-\tfrac12.
\]
On the single positive half-wave they give $\theta=\arctan(6\kappa)$ and $\theta+\kappa L=\pi-\arctan(2\kappa)$. The Taylor expansion of $\arctan$ gives $L=\pi/\kappa-8+O(\kappa^2)$. The normalization $\kappa^{-1}$ makes the initial amplitude of order one and is convenient for radial transport. These endpoint fluxes are choices of the comparison field, not boundary conditions imposed on a minimizer.

\begin{figure}[!htbp]
\centering
\includegraphics[width=.96\linewidth]{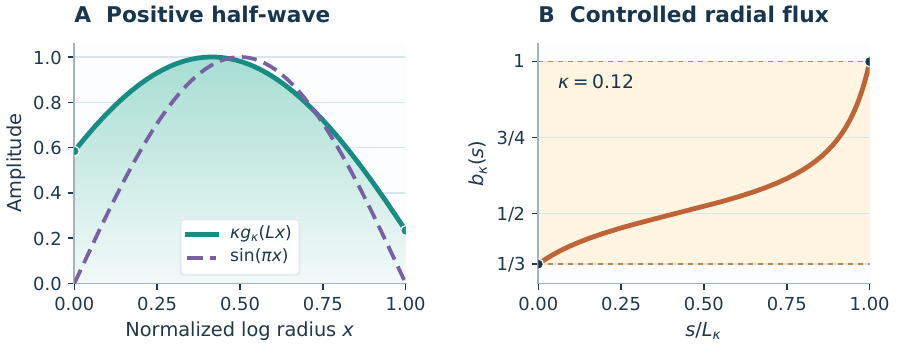}
\caption{(A) The exact positive barrier $\kappa g_\kappa$ (with $\kappa=0.12$) and the normalized sine trial half-wave. (B) The radial flux $b_\kappa$ increases from $1/3$ to $1$, ensuring a uniformly positive coefficient in the zero-set remainder for sufficiently small $\kappa$. The horizontal coordinate in (A) normalizes each logarithmic interval to $[0,1]$.}\label{fig:barrier}
\end{figure}

With these radii, in $\rho_\kappa<r<R_+$ take
$s=\log(r/\rho_\kappa)$ and
\begin{equation}\label{eq:g}
 g_\kappa(s)=\frac{\sin(\theta_\kappa+\kappa s)}{\kappa},\qquad
 b_\kappa(s)=\tfrac12-\kappa\cot(\theta_\kappa+\kappa s).
\end{equation}
The argument of the sine increases from $\arctan(6\kappa)$ to
$\pi-\arctan(2\kappa)$. Hence $g_\kappa>0$,
$b_\kappa(0)=1/3$, $b_\kappa(L_\kappa)=1$, and $b_\kappa$ increases.
For definiteness restrict $0<\kappa\le1/6$ in the small-parameter estimates, decreasing this upper bound when needed. Both endpoint angles divided by $\kappa$ lie between $1$ and $6$, since $x/2\le\arctan x\le x$ for $0\le x\le1$. With $m_L(s)=\min(s,L-s)$, the elementary inequality $(2/\pi)\min(x,\pi-x)\le\sin x\le\min(x,\pi-x)$ gives the explicit bounds
\[
 \frac{2}{\pi}(1+m_L(s))\le g_\kappa(s)\le 6(1+m_L(s)).
\]
In particular,
\begin{equation}\label{eq:gsize}
 g_\kappa(s)\asymp 1+m_L(s),\qquad m_L(s)=\min(s,L-s),
       \quad L=L_\kappa,\quad 0\le s\le L.
\end{equation}
In \eqref{eq:annular} the outer trace is zero. The inner trace has a
positive coefficient and Lemma~\ref{lem:angular} gives a positive
$t^2$ remainder for small $\kappa$. Using \eqref{eq:relative} inside
the inner ball gives for every competitor
\[
 J_\alpha(u)-J_\alpha(H)\ge-\alpha\int_{Z\cap B_{\rho_\kappa}}t .
\]
In particular $M_\Omega(\alpha)\le C R_+^3e^{-3\pi/\kappa}$. To see the scale directly, $\pi-\kappa L_\kappa=\arctan(6\kappa)+\arctan(2\kappa)\le8\kappa$, whence
\[
 R_+e^{-\pi/\kappa}\le\rho_\kappa\le e^8R_+e^{-\pi/\kappa}.
\]
The right side of the energy comparison is at most $\alpha|B_1|\rho_\kappa^3$ in absolute value. Thus the cubic exponent comes from the volume of the inner ball. Figure~\ref{fig:barrier} shows the oscillatory radial mode and the bounded radial flux.

\subsection{A competitor with an open zero phase}
\begin{lemma}[Exact deformation cost]\label{lem:deformation}
Let $v\in W^{1,\infty}(\R^3_+)$ be supported in
$\overline B_R\cap\{z\ge0\}$, with $\overline B_R\subset\Omega$,
$\|\nabla v\|_\infty\le1/2$ and $v(x',0)\ge0$. There is an odd
Lipschitz competitor $u_v$ with a gap $|z|\le v(x',0)$ and cost
\begin{equation}\label{eq:deform}
 J_\alpha(u_v)-J_\alpha(H)=
 \int_{\R^3_+}\frac{|\nabla v|^2}{1+v_y}\dd x'\dd y
 -2\alpha\int_{\R^2}\bigl(\sqrt{|x'|^2+v(x',0)^2}-|x'|\bigr)\dd x'.
\end{equation}
In particular the right-hand side is at most
\begin{equation}\label{eq:deformerr}
 \calQ_\alpha(v)+2\int_{\R^3_+}|\nabla v|^3
       +\frac{\alpha}{4}\int_{\R^2}\frac{|v(x',0)|^4}{|x'|^3}\dd x'.
\end{equation}
\end{lemma}
\begin{proof}
For fixed $x'$, map $y\ge0$ to $z=y+v(x',y)$. The derivative lies
between $1/2$ and $3/2$, so the map is increasing and its inverse is
Lipschitz in $(x',z)$. Define $u_v=y$ on the image, put $u_v=0$ below
the graph in the upper half-space, and extend oddly. The pieces agree
on the graph. The map fixes the upper endpoint of each vertical
section of the ball and all points above it. Hence $u_v-H$ is
supported in $\overline B_R$. On the upper nonzero phase,
$w(x',z)=v(x',y)$. Implicit differentiation gives
\[
 \partial_{x_i}w=\frac{\partial_{x_i}v}{1+v_y},\qquad
 \partial_z w=\frac{v_y}{1+v_y},\qquad \dd x'\dd z=(1+v_y)\dd x'\dd y.
\]
The two halves contribute equally. Integrating $z/\sqrt{|x'|^2+z^2}$
from $0$ to $v(x',0)$ gives the second term of \eqref{eq:deform}.
For $a>0$, $h\ge0$,
\[
 0\le\frac{h^2}{2a}-(\sqrt{a^2+h^2}-a)
 =\frac{h^4}{2a(\sqrt{a^2+h^2}+a)^2}\le\frac{h^4}{8a^3}.
\]
Together with $|(1+v_y)^{-1}-1|\le2|\nabla v|$ this gives
\eqref{eq:deformerr}, also when its last term is infinite.
\end{proof}

The illustrative opening in Figure~\ref{fig:phase} is obtained, on the unit ball, from the deformation
\[
 v(x',y)=\delta\left(1-\frac{|x'|^2+y^2}{a^2}\right)_+^2,
 \qquad a=0.73,\quad \delta=0.18.
\]
Indeed $\|\nabla v\|_\infty=8\delta/(3\sqrt{3}a)<1/2$. For $|x'|<a$, the vertical map carries $[0,\sqrt{a^2-|x'|^2}]$ to $[v(x',0),\sqrt{a^2-|x'|^2}]$. Thus the positive-volume gap is contained in $\overline B_a$, and the deformation fixes the boundary of the unit ball. This example illustrates admissibility only; the next proposition uses a different, spectral trial deformation to prove a negative energy difference.

\begin{proposition}[Instability and a matching lower bound]\label{prop:gain}
For every $\alpha>\Lambda$ an odd Lipschitz competitor has energy
strictly below $J_\alpha(H)$. For small $\kappa>0$,
$M_\Omega(\alpha)\ge cR_-^3 e^{-3\pi/\kappa}$.
\end{proposition}
\begin{proof}
Set $R=R_-/2$, choose $l>\pi/\kappa$, and put $r_*=Re^{-l}$.
On $r_*<r<R$ in the upper half-space take
\[
 V(r,\omega)=r^{-1/2}\sin\!\left(\frac{\pi}{l}\log\frac{r}{r_*}\right)
                      F_\alpha(\omega_3),
\]
extended by zero. This is Lipschitz for each fixed annulus, has
nonnegative equatorial trace and vanishes on both spherical ends.
By \eqref{eq:cylform},
\begin{equation}\label{eq:Qtrial}
 \calQ_\alpha(V)=\tfrac12\|F_\alpha\|_2^2 l
                       \bigl(\pi^2/l^2-\kappa^2\bigr)<0.
\end{equation}
In \eqref{eq:deformerr} take $v=\varepsilon V$. Its two error integrals
are finite since $r_*>0$, and are of orders $\varepsilon^3$ and
$\varepsilon^4$. Small positive $\varepsilon$ gives strict instability
at every supercritical parameter. By \eqref{eq:relative}, a strict gain
requires $\int_Zt>0$.

For a uniform bound take $l=\pi/\kappa+1$. The right-hand side of
\eqref{eq:Qtrial} is
$-\|F_\alpha\|_2^2\kappa^2(2\pi+\kappa)/(2(\pi+\kappa))\le-c\kappa^2$.
Writing $y=\log(r/r_*)$, the sine is bounded by $\kappa y$ and its
$y$-derivative by $\kappa$. Lemma~\ref{lem:spectral} gives
\[
 |\nabla V|\le C\kappa r^{-3/2}(1+y),\qquad
 \|\nabla V\|_\infty\le C\kappa r_*^{-3/2}.
\]
Integration with the bulk and planar volume elements, respectively,
gives the bounds
\begin{align*}
 \int_{\R^3_+}|\nabla V|^3&\le C\kappa^3 r_*^{-3/2}
                 \int_0^\infty e^{-3y/2}(1+y)^3\dd y,\\
 \int_{\R^2}|V(x',0)|^4|x'|^{-3}\dd x'
      &\le C\kappa^4 r_*^{-3}\int_0^\infty e^{-3y}y^4\dd y .
\end{align*}
Choose $\varepsilon=\delta r_*^{3/2}/\kappa$ for a fixed sufficiently
small $\delta>0$. The Lipschitz constraint holds and \eqref{eq:deformerr}
bounds the energy difference by
$r_*^3(-c\delta^2+C\delta^3+C\delta^4)$. Since
$r_*^3=(R_-/2)^3e^{-3\pi/\kappa-3}$, this proves the claim. More precisely, the half-wave is unstable exactly when $l>\pi/\kappa$; taking an excess length of one makes the negative quadratic contribution of order $\kappa^2$. The amplitude choice cancels that factor while leaving all nonlinear errors controlled by the same $r_*^3$ volume factor. Thus the lower and upper estimates have the same exponential order, with no power of $\kappa$ lost.
\end{proof}

\subsection{The first weighted moment}
\begin{lemma}[A convexity estimate]\label{lem:weighted}
$M_\Omega$ is convex and nondecreasing. Every minimizer at $\alpha>0$
satisfies $I_\alpha\in\partial M_\Omega(\alpha)$, where $\partial$
denotes the convex subdifferential. In particular
$I_\alpha\asymp\kappa^{-3}e^{-3\pi/\kappa}$ near threshold.
\end{lemma}
\begin{proof}
For each fixed admissible $u$, define $i(u)=\int_{\{u=0\}\cap\Omega}t$ and $e(u)=\tfrac12\int_{\{u\ne0\}\cap\Omega}|\nabla(H-u)|^2$. The admissible class is independent of $\alpha$. Identity~\eqref{eq:relative} gives the exact representation
\begin{equation}\label{eq:envelope}
 M_\Omega(\alpha)=\sup_{u\in\calA_H(\Omega)}\{\alpha i(u)-e(u)\}.
\end{equation}
For $\alpha_0,\alpha_1\ge0$ and $0\le\lambda\le1$, each affine function in this supremum at $(1-\lambda)\alpha_0+\lambda\alpha_1$ is at most $(1-\lambda)M_\Omega(\alpha_0)+\lambda M_\Omega(\alpha_1)$. Taking the supremum proves convexity. Since $0\le i(u)\le |\Omega|$, the supremum is nondecreasing and $|\Omega|$-Lipschitz. A minimizer $u_\alpha$ attains the supremum at $\alpha$ and $i(u_\alpha)=I_\alpha$. Evaluating its affine function at $\beta$ gives
\[
 M_\Omega(\beta)\ge M_\Omega(\alpha)+(\beta-\alpha)I_\alpha
                       \qquad(\beta\ge0).
\]
This is exactly the defining supporting-line inequality for $I_\alpha\in\partial M_\Omega(\alpha)$. For $\beta_-<\alpha<\beta_+$ it implies
\[
 \frac{M_\Omega(\alpha)-M_\Omega(\beta_-)}{\alpha-\beta_-}
 \le I_\alpha\le
 \frac{M_\Omega(\beta_+)-M_\Omega(\alpha)}{\beta_+-\alpha}.
\]
There is no need to assume differentiability of the minimum value or uniqueness of the minimizer. Put $\kappa_+=\kappa+\kappa^2$. By \eqref{eq:expansion},
$\alpha(\kappa_+)-\alpha(\kappa)\asymp\kappa^3$ and
$e^{-3\pi/\kappa_+}\le e^{3\pi}e^{-3\pi/\kappa}$.
The forward secant gives the upper bound. For the reverse inequality
put $\kappa_-=\kappa-K\kappa^2$, keeping $K>0$ fixed. The exponential
at $\kappa_-$ is at most $e^{-3\pi K}e^{-3\pi/\kappa}$. By the two
energy bounds, $K$ can be chosen so that
$M_\Omega(\alpha(\kappa_-))\le M_\Omega(\alpha)/2$. For all sufficiently
small $\kappa$, $\kappa_->0$ and the backward parameter difference is
comparable to $\kappa^3$. The backward secant supplies the lower bound,
including at points where $M_\Omega$ has several supporting slopes.
\end{proof}

\section{Rescaling, compactness and the critical profile}\label{sec:transport}

Write $(\rho,T,L,g,b)=(\rho_\kappa,T_\kappa,L_\kappa,g_\kappa,b_\kappa)$.
In this section and the next we work in rescaled coordinates and put
\[
 U_\kappa(X)=u_\alpha(\rho X)/\rho,\quad
 w_\kappa=H-U_\kappa,\quad
 \widehat Z_\kappa=\{U_\kappa=0\},\quad
 \widehat P_\kappa=\{U_\kappa\ne0\}.
\]
On $\mathcal D_\kappa=\{1<r<T\}$ use $s=\log r$ and the field $A_\kappa$
of \eqref{eq:field}. In these coordinates the relative energy is
$-\rho^{-3}M_\Omega(\alpha)$. Below $c,C>0$ are uniform for all minimizers, small $\kappa$, and all domains with the fixed radii in \eqref{eq:domain}. The following bounds explain the convention. The spectral quantities satisfy $0<c_F\le F_\alpha\le C_F$, $\|F_\alpha\|_{C^1}\le C_F$ and $\Lambda\le\alpha\le C_\alpha$ on a fixed compact parameter interval by Lemma~\ref{lem:spectral}. The constants in \eqref{eq:gsize} are absolute, $1/3\le b\le1$, and the coefficient in \eqref{eq:angularineq} is at least $2/9$ for $\kappa\le1/6$. Consequently $r|A_\kappa|\le C_A$ with $C_A$ independent of $\kappa$. The gain bounds of Section~\ref{sec:energy} give
\[
 c(R_-/R_+)^3\le\rho^{-3}M_\Omega(\alpha)\le C.
\]
The fixed secant separation in Lemma~\ref{lem:weighted} depends only on the ratio of the gain constants, hence only on the radius bounds. In particular $c\le\kappa^3\rho^{-3}I_\alpha\le C$. Local compactness bounds may additionally depend on the fixed observation radius, and cap estimates on the fixed cap. Neither dependence is used at radii or caps varying with $\kappa$. The proof of ordinary volume below uses only a fixed meridian band and a fixed terminal shell.

\begin{lemma}[Core mass and bounded remainders]\label{lem:defect}
With $w=w_\kappa$, $\widehat P=\widehat P_\kappa$ and
$\widehat Z=\widehat Z_\kappa$, one has
\begin{align}
 &\int_{\widehat P\cap B_1}|\nabla w|^2+
 \int_{\widehat P\cap\mathcal D_\kappa}|\nabla w+A_\kappa w|^2+
 \int_{1<|x'|<T}\frac{w(x',0)^2}{|x'|}\dd x'\notag\\
 &\hspace{25mm}+\int_{\partial B_1}w^2\dd S+
                   \int_{\widehat Z}t^2\le C,\qquad
               \int_{\widehat Z\cap B_1}t\ge c. \label{eq:defect}
\end{align}
Consequently $D_\alpha\asymp\rho^3$.
\end{lemma}
\begin{proof}
The outer trace of $w$ is zero and the inner trace term in
\eqref{eq:annular} is $\tfrac16\int_{\partial B_1}w^2$.
By \eqref{eq:angularineq} the annular zero-set term is at least
$c\int_{\widehat Z\cap\mathcal D_\kappa}t^2$. The equatorial
coefficient is $\alpha\ge\Lambda$. Add the relative energy on $B_1$.
The sum of these positive terms and
$\tfrac12\int_{\widehat P\cap B_1}|\nabla w|^2$ is at most
\[
 \alpha\int_{\widehat Z\cap B_1}t-\rho^{-3}M_\Omega(\alpha).
\]
It is nonnegative, whereas $\rho^{-3}M_\Omega(\alpha)\ge c$ by
Proposition~\ref{prop:gain} and \eqref{eq:scale}. This proves the core
lower bound and bounds every remainder above. The contribution of
$B_1$ to the second moment is at most $|B_1|$. For its lower bound,
Cauchy--Schwarz gives
\[
 c^2\le\left(\int_{\widehat Z\cap B_1} t\right)^2
 \le |B_1|\int_{\widehat Z\cap B_1}t^2.
\]
Multiplying by $\rho^3$ proves the two-sided estimate.
\end{proof}

\subsection{Radial transport}
Define on the cylinder $[0,L]\times\Sph^2$
\[
 Y_\kappa(s,\omega)=e^{s/2}w_\kappa(e^s\omega),\qquad
 V_\kappa=Y_\kappa/g,\qquad W_\kappa=V_\kappa(L/2,\cdot).
\]
Norms in the next lemma are in $L^2(\Sph^2)$. These Sobolev functions
of $s$ have continuous representatives with values in that space.
\begin{lemma}[Transport to the midpoint]\label{lem:transport}
\begin{align}
 \int_0^L g^2\|\partial_s V_\kappa\|_2^2\dd s&\le C,\qquad
                  \sup_{0\le s\le L}\|V_\kappa(s)\|_2\le C, \label{eq:transport}\\
 \|V_\kappa(s)-W_\kappa\|_2&\le C(1+m_L(s))^{-1/2}. \label{eq:mid}
\end{align}
In particular, on $[S,L-D]$ the distance to $V_\kappa(S)$ is at most
$C\{(1+S)^{-1/2}+(1+D)^{-1/2}\}$ whenever $0\le S\le L-D$.
\end{lemma}
\begin{proof}
The radial component of the defect equals
\[
 \partial_rw_\kappa+(b/r)w_\kappa
        =r^{-3/2}g\,\partial_s V_\kappa.
\]
On the zero set it equals $(1+b)\omega_3$ a.e., so its square there is
bounded by $4t^2$. Integration with $\dd X=r^3\dd s\dd\omega$ and
\eqref{eq:defect} gives the first estimate in \eqref{eq:transport}.
The inner trace gives $\|V_\kappa(0)\|_2\le C$ since $g(0)\asymp1$.
For any $s_1<s_2$ the fundamental theorem of calculus and
Cauchy--Schwarz bound the oscillation by
$C(\int_{s_1}^{s_2}g^{-2})^{1/2}$. For instance, using $g(s)\ge(2/\pi)(1+m_L(s))$ from Section~\ref{sec:energy},
\[
 \int_0^L g^{-2}\dd s\le \frac{\pi^2}{2}\int_0^{L/2}(1+s)^{-2}\dd s\le\frac{\pi^2}{2}.
\]
Between $s$ and $L/2$ the same comparison bounds the integral by $(\pi^2/4)/(1+m_L(s))$, giving \eqref{eq:mid}. Splitting the integral from
$S$ to $L-D$ at the midpoint when necessary gives the last bound.
\end{proof}

\subsection{Compactness in fixed balls}
\begin{proposition}[Variational compactness]\label{prop:compact}
Every sequence in Theorem~\ref{thm:profile} has a subsequence satisfying
\eqref{eq:strongprofile}, local $L^1$ convergence of the two indicated
phase indicators, global minimality of the limit and \eqref{eq:corepositive}.
These conclusions also hold for a sequence of domains satisfying
\eqref{eq:domain} with common radii.
\end{proposition}
\begin{proof}
In $B_1$ the gradient is controlled by \eqref{eq:defect} on the nonzero
set and equals $e_3$ for $w_\kappa$ on the zero set. Poincar\'e's
inequality with the boundary trace gives an $L^2(B_1)$ bound for
$w_\kappa$. In $1<r<R$ fixed, \eqref{eq:transport} and \eqref{eq:gsize}
bound $w_\kappa$ in $L^2$. There $|A_\kappa|\le C/r$ and on $\widehat P$
we have
$|\nabla w_\kappa|^2\le2|\nabla w_\kappa+A_\kappa w_\kappa|^2+
2|A_\kappa w_\kappa|^2$. On $\widehat Z$ the gradient is again $e_3$.
This proves local $H^1$ bounds. A diagonal subsequence $U_j$ converges
weakly in $H^1_{\rm loc}$, strongly in $L^2_{\rm loc}$ and a.e.\ to a
function $U_*$. Every fixed ball eventually lies inside the rescaled
domains since $R_-/\rho_j\to\infty$.

For the energy comparison take $W\in H^1_{\rm loc}$ equal to $U_*$
outside $B_R$. Choose a cutoff $\chi$ equal to one on $B_R$ and zero
off $B_{R+a}$, with $0\le\chi\le1$ and $|\nabla\chi|\le C/a$.
Compare $U_j$ with $\chi W+(1-\chi)U_j$ in $B_{R+2a}$. In the shell
$D_a=B_{R+a}\setminus\overline B_R$ we have $W=U_*$. The cutoff derivative term $(U_*-U_j)\nabla\chi$ tends to zero in $L^2$ for fixed $a$, by strong $L^2$ convergence. Its cross term against $\chi\nabla U_*+(1-\chi)\nabla U_j$ is $o_j(1)$ by the uniform local gradient bound; its square is also $o_j(1)$. Convexity bounds the remaining squared gradient by
$\chi|\nabla U_*|^2+(1-\chi)|\nabla U_j|^2$. Subtract the old shell
energy before taking limits. Its gradient contribution leaves at most
$\int_{D_a}\chi|\nabla U_*|^2/2$, and the increase in phase cost is
at most $C|D_a|$. Thus
\[
 J_{\alpha_j}(U_j;B_R)\le J_{\alpha_j}(W;B_R)
 +\tfrac12\int_{D_a}|\nabla U_*|^2+C|D_a|+o_j(1).
\]
Take $j\to\infty$ at fixed $a$, using uniform convergence of the coefficients,
and then let $a\downarrow0$. This gives
$\limsup_j J_{\alpha_j}(U_j;B_R)\le J_\Lambda(W;B_R)$.
With $W=U_*$, each energy term is separately lower semicontinuous,
so both converge and the gradients converge strongly. On
$\{U_*\ne0\}$ the nonzero indicators tend to one a.e. Their weighted
integrals converge on the whole ball, and the weight is at least
$1/2$. Consequently the measure of
$\{U_j\ne0\}\cap\{U_*=0\}\cap B_R$ tends to zero as well. This gives
both indicator convergences. The inequality for general $W$ proves
minimality, and the bounded weight $t$ permits passage to the limit
in the core bound.
\end{proof}

\subsection{The tail on each hemisphere}
Work along the subsequence of Proposition~\ref{prop:compact}. On each
bounded interval of $s\ge0$, $g_{\kappa_j}\to s+6$ in $C^1$ and
$b_{\kappa_j}\to\tfrac12-(s+6)^{-1}$. Write
\[
 w_*=H-U_*,\qquad V_*(s,\omega)=\frac{e^{s/2}w_*(e^s\omega)}{s+6},\qquad
 A_\infty=-\nabla\log\bigl(r^{-1/2}(6+\log r)F_\Lambda(t)\bigr).
\]
Strong convergence on fixed annuli, followed by exhaustion, yields
\begin{gather}
 \int_0^\infty (s+6)^2\|\partial_s V_*\|_2^2\dd s\le C,\qquad
 \sup_{s\ge0}\|V_*(s)\|_2\le C, \label{eq:limittransport}\\
 \int_{\{U_*\ne0\}\setminus B_1}|\nabla w_*+A_\infty w_*|^2+
 \int_{\{U_*=0\}}t^2+
 \int_{|x'|>1}\frac{w_*(x',0)^2}{|x'|}\dd x'\le C .\label{eq:limitdef}
\end{gather}
Indeed, on each annulus the one-sided coefficients are uniformly bounded
and converge uniformly on each closed side. The defects converge in
$L^2$, hence their squares converge in $L^1$. Multiplication by phase
indicators converging in measure preserves their integrated limit.
The trace operator is continuous there. This also gives convergence
of $V_{\kappa_j}(S)$ at every fixed radial trace $S\ge0$.

\begin{lemma}[Angular profile and intermediate radii]\label{lem:cap}
There is $\calB\in L^2(\Sph^2)$ with
\begin{equation}\label{eq:tailrate}
 \|V_*(s)-\calB\|_2=o(s^{-1/2}).
\end{equation}
On the upper and lower open hemispheres $\calB$ equals $B_+F_\Lambda(t)$
and $-B_-F_\Lambda(t)$, respectively, for real constants $B_\pm$.
Moreover $W_{\kappa_j}\to\calB$ in $L^2(\Sph^2)$, and for each
$0<\delta<\pi/2$,
\begin{equation}\label{eq:middle}
 \sup_{\delta\le q\le\pi-\delta}
       \bigl\|V_{\kappa_j}(q/\kappa_j)-\calB\bigr\|_2\to0 .
\end{equation}
\end{lemma}
\begin{proof}
Integrate $\partial_sV_*$ between $s$ and $S>s$. Since
$\int_s^\infty(y+6)^{-2}\dd y=(s+6)^{-1}$, the resulting bound is
\[
 \frac{1}{\sqrt{s+6}}\left(\int_s^\infty(y+6)^2
                  \|\partial_yV_*(y)\|_2^2\dd y\right)^{1/2}.
\]
It first gives the Cauchy criterion at infinity, then \eqref{eq:tailrate}
by \eqref{eq:limittransport}.

Fix a cap $\Sigma_d^+=\{\omega_3>d\}$ or $\Sigma_d^-=\{\omega_3<-d\}$
with $0<d<1$ and put $F=F_\Lambda(t)$. The angular component of
$\nabla w_*+A_\infty w_*$ is
$r^{-3/2}(s+6)F\nabla_\Sigma(V_*/F)$. Its squared integral on the nonzero
set is bounded by \eqref{eq:limitdef}. On the zero set it has size at
most $C$, since $w_*=z$, $\nabla w_*=e_3$ a.e.\ there and
$|A_\infty|\le C/r$ for $r\ge1$. On the cap $1\le t^2/d^2$, so the second
term of \eqref{eq:limitdef} controls the remaining integral. Thus
\[
 \int_0^\infty(s+6)^2\|\nabla_\Sigma(V_*/F)\|_{L^2(\Sigma_d^\pm)}^2
             \dd s<\infty .
\]
Choose $s_k\in(k,k+1)$ for which these gradient norms tend to zero.
Poincar\'e's inequality on the connected cap and
$V_*(s_k)/F\to\calB/F$ in $L^2$ imply that $\calB/F$ is constant there.
Nested caps exhaust each open hemisphere. The equator is null for
spherical measure, so the two constants identify the full $L^2$ limit.

For fixed $S$, the triangle inequality and \eqref{eq:mid} give
\[
 \limsup_{j\to\infty}\|W_{\kappa_j}-\calB\|_2
 \le C(1+S)^{-1/2}+\|V_*(S)-\calB\|_2 .
\]
Let $S\to\infty$. If $s=q/\kappa_j$ with
$\delta\le q\le\pi-\delta$, then $m_L(s)\to\infty$ uniformly
there by \eqref{eq:scale}. Another application of \eqref{eq:mid}
gives \eqref{eq:middle}.
\end{proof}
Multiplication of \eqref{eq:tailrate} by $s+6$ and subtraction of
$s\calB$ gives \eqref{eq:tail}. The signs and nonvanishing of its
coefficients require information about the zero set and are proved below.

\section{Recovering zero-phase volume from meridian slices}\label{sec:slicing}

\begin{figure}[!t]
\centering
\includegraphics[width=.93\linewidth]{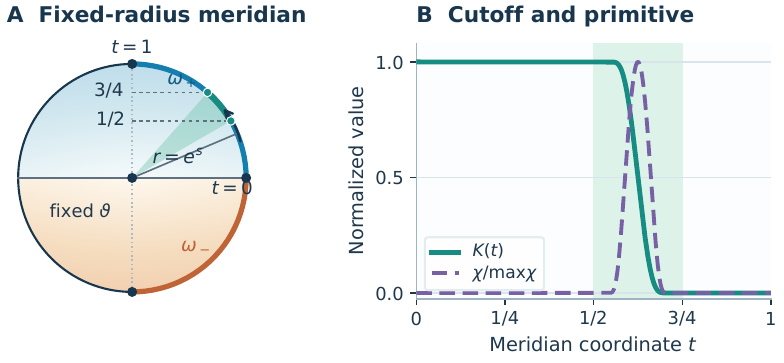}
\caption{Meridian coordinates and the cutoff mechanism. (A) At fixed $s$ and azimuth $\vartheta$, the parameter $t$ moves from the equator toward the pole. (B) A schematic smooth nonnegative cutoff $\chi$ of integral one is supported inside $(1/2,3/4)$; its primitive $K(t)=\int_t^1\chi$ is one near the equator and zero above the cutoff. Neither panel makes a free-boundary regularity assumption.}\label{fig:meridian}
\end{figure}

A meridian is obtained by fixing the azimuth $\vartheta$ and moving from the equator toward a pole. We use $t=|\omega_3|$, rather than the polar angle, as its parameter. At a fixed log radius $s$, the point on the upper or lower hemisphere is $e^s\omega_\pm(t,\vartheta)$. In particular the physical radial coordinate is not varied during this one-dimensional integration. See Figure~\ref{fig:meridian}. Parameterize the two hemispheres by
\[
 \omega_\pm(t,\vartheta)=
  \bigl(\sqrt{1-t^2}\cos\vartheta,\sqrt{1-t^2}\sin\vartheta,\pm t\bigr),
 \qquad 0<t<1,\quad 0\le\vartheta<2\pi .
\]
The endpoints $t=0$ and $t=1$ are respectively the equator and the poles. The coordinate tangent vectors are orthogonal with squared lengths $(1-t^2)^{-1}$ and $1-t^2$, so their area factor is one. Thus $\dd\omega=\dd t\dd\vartheta$, $\dd X=e^{3s}\dd s\dd t\dd\vartheta$, and the squared spherical gradient is
$(1-t^2)|\partial_tf|^2+(1-t^2)^{-1}|\partial_\vartheta f|^2$.
Put
\[
 p^\pm(s,t,\vartheta)=\frac{\pm Y_\kappa(s,\omega_\pm)}{F_\alpha(t)},
 \qquad Q(t)=\frac{t}{F_\alpha(t)},\qquad P^\pm(s)=p^\pm(s)/g(s).
\]
To distinguish the last pair of amplitudes from the nonzero phase,
we retain a hat on the physical sets $\widehat P,\widehat Z$.
On $\widehat Z$, both signed functions satisfy
\begin{equation}\label{eq:pzero}
 p^\pm=e^{3s/2}Q(t),\qquad
 \partial_t p^\pm=e^{3s/2}Q'(t)\quad\text{a.e.}
\end{equation}
The derivative statement follows by locality. From
Lemma~\ref{lem:spectral}, $c\le Q'\le C$ on $[0,3/4]$,
$Q=t+O(t^2)$ and $Q'=1+O(t)$ as $t\downarrow0$, uniformly.

\subsection{Sobolev slicing and measurability}
No regularity of the free boundary is needed below. In particular we do not integrate a normal flux over the boundary of $\widehat Z$, assume a graphical representation, or invoke a varifold regularity theorem. The only differentiability along the meridians is a property of the ambient Sobolev function.

Here are details. For each fixed $\kappa$, the map $(s,t,\vartheta)\mapsto e^s\omega_\pm(t,\vartheta)$ on $(0,L)\times(0,3/4)\times\Sph^1$ is a smooth coordinate map with positive Jacobian $e^{3s}$. In local angular charts it is bi-Lipschitz up to $t=0$ on this finite cylinder. Constants in that change of coordinates need not be uniform in $L$; the estimates below instead use the exact Jacobian and the metric factor $1-t^2\ge7/16$. The functions $w_\kappa$, their weak derivatives and the phase indicators can be chosen measurable; their pullbacks are measurable and changes on a null set affect only a null set of the cylinder. Since $F_\alpha$ is positive and smooth, $p^\pm$ is a Sobolev function in these charts. The characterization of Sobolev functions by absolutely continuous representatives on almost every coordinate line (see \cite[Section 4.9]{EG}) yields $H^1(0,3/4)$ meridian slices for almost every $(s,\vartheta)$. Approximation by smooth functions and continuity of the trace identify the endpoint values with the ordinary equatorial Sobolev trace. Locality gives \eqref{eq:pzero} on the measurable zero set, including when a slice intersects it in a noninterval set. The one-dimensional product rule applies to $p^2$, which belongs to $W^{1,1}$ there.

For fixed $\kappa$ the integrands in the linear and quadratic identities are integrable by Fubini, Cauchy--Schwarz and the finite-cylinder Sobolev bounds; the uniform versions are proved below. Thus angular integration defines measurable functions of $s$. Multiplication by any bounded Borel $f$ preserves integrability. This is sufficient for the pushforward in Theorem~\ref{thm:distribution}, since its radial map is Borel and the weight $t\1_{Z_\alpha}$ is integrable. The possible clipped endpoint contribution is handled separately on $B_1$; no change of variables through a free boundary is involved. Away from the origin the phase coefficient is locally Lipschitz, whereas it is discontinuous at the origin for $\alpha>0$. Results on free-boundary regularity for variable coefficients, such as \cite{DESTvar}, are therefore not invoked across the singular point, and none are prerequisites for these arguments.

\subsection{Two slicing identities}
Choose $\chi\in C_c^\infty((1/2,3/4))$, $\chi\ge0$, $\int_0^1\chi=1$,
and put $K(t)=\int_t^1\chi(q)\dd q$. Below a hemispherical integral
is over $(t,\vartheta)$ with measure $\dd\omega$ in the indicated
chart. Indicators in that integral are evaluated at $e^s\omega_\pm$.
Define
\[
 a^\pm(s)=\int_\Sigma\chi p^\pm\dd\omega,\qquad
 z^\pm(s)=\int_\Sigma KQ'\1_{\widehat Z}\dd\omega .
\]

\begin{lemma}[Linear slicing]\label{lem:linear}
There are $d^\pm\in L^2(0,L)$ such that for a.e.\ $s$,
\begin{equation}\label{eq:linear}
 e^{3s/2}z^\pm=a^\pm-d^\pm,\qquad
 |a^\pm(s)|\le Cg(s),\qquad \|d^\pm\|_{L^2(0,L)}\le C .
\end{equation}
The nonnegative $z^\pm$ bounds below a constant times the angular
measure of $\widehat Z$ on $0<t<1/2$ and is bounded above by a constant
times its angular measure on the full corresponding hemisphere.
\end{lemma}
\begin{proof}
On $0\le t\le3/4$ the meridian coordinates have bounded metric factors.
Almost all radial and azimuthal slices are $H^1$ in $t$, and their trace
at $t=0$ agrees with the equatorial trace by local Sobolev approximation.
Integration by parts gives
\[
 \int_0^1\chi p\dd t-p(0)=\int_0^1 K\partial_tp\dd t.
\]
Use \eqref{eq:pzero} on $\widehat Z$. This gives \eqref{eq:linear} with
\[
 d^\pm(s)=\int_0^{2\pi}p^\pm(s,0,\vartheta)\dd\vartheta+
             \int_\Sigma K\1_{\widehat P}\partial_tp^\pm\dd\omega .
\]
Since $F_\alpha(0)=1$, the squared integral of the equatorial trace
of $p^\pm$ with respect to $\dd s\dd\vartheta$ is exactly the planar
integral in \eqref{eq:defect}. The angular part of the annular defect
is $\pm r^{-3/2}F_\alpha\nabla_\Sigma p^\pm$. Hence
\begin{equation}\label{eq:angularP}
 \sum_\pm\int_0^L\int_{\{t<3/4\}}
       \1_{\widehat P}|\partial_t p^\pm|^2\dd\omega\dd s\le C ,
\end{equation}
since $1-t^2\ge7/16$ there. Cauchy--Schwarz in the angular variables
bounds $\|d^\pm\|_2$. By \eqref{eq:transport},
$\|p^\pm(s)\|_{L^2(\Sigma)}\le Cg(s)$. The two comparisons for $z^\pm$
follow from the bounds for $Q'$ and $K=1$ on $[0,1/2]$.
\end{proof}

\subsection{Quadratic slicing: the radial density}
We now pass from the one-dimensional product rule to an actual density in the radial coordinate. Set
\begin{align*}
 j_\kappa(s)&=e^{3s}\sum_\pm\int_\Sigma t\,\1_{\widehat Z}(e^s\omega_\pm)\dd\omega,\\
 A(s)&=\tfrac12\sum_\pm\int_\Sigma\chi |P^\pm(s)|^2\dd\omega.
\end{align*}
By Fubini, the image of $t\1_{\widehat Z}\dd X$ on $\mathcal D_\kappa$ under $X\mapsto\log r$ has density $j_\kappa$ with respect to $\dd s$. The factor $e^{3s}$ is the volume Jacobian, not an additional weight.

\begin{lemma}[Quadratic slicing and its density error]\label{lem:quadratic}
For all sufficiently small $\kappa>0$,
\begin{equation}\label{eq:radialdensity}
 \int_0^L|j_\kappa(s)-g(s)^2A(s)|\dd s
       \le C(1+\kappa^{-3/2}).
\end{equation}
In particular, for any bounded Borel function $f$ on $[0,L]$,
\begin{align}
 \int_{\widehat Z\cap\mathcal D_\kappa}t f(\log r)\dd X
 &=\int_0^L f(s)g(s)^2A(s)\dd s+\mathcal R(f),\label{eq:quadratic}\\
 |\mathcal R(f)|&\le C(1+\kappa^{-3/2})\|f\|_\infty .\notag
\end{align}
The constants are independent of the minimizer and of small $\kappa$.
\end{lemma}
\begin{proof}
On almost every meridian the function $p^2$ is absolutely continuous on $[0,3/4]$. Since $K(0)=1$, $K'= -\chi$ and $K=0$ on $[3/4,1]$, integration by parts gives
\[
 \int_0^1\chi p^2\dd t-p(0)^2=2\int_0^1 Kp\,\partial_tp\dd t.
\]
On $\widehat Z$, both $p$ and its derivative are prescribed by \eqref{eq:pzero}; on $\widehat P$ we keep the derivative term. Integrating in $\vartheta$ gives, for either sign and almost every $s$,
\begin{align*}
 2e^{3s}\int_\Sigma KQQ'\1_{\widehat Z}\dd\omega
 ={}&\int_\Sigma\chi p^2\dd\omega
 -\int_0^{2\pi}p(s,0,\vartheta)^2\dd\vartheta\\
 &-2\int_\Sigma K\1_{\widehat P}p\,\partial_t p\dd\omega.
\end{align*}
Dividing by two and summing the two signs gives the exact identity
\begin{equation}\label{eq:slice_residual}
 j_\kappa-g^2A=E_{\rm geom}-E_{\rm tr}-E_{\rm mix},
\end{equation}
where each term is a measurable function of $s$ and
\begin{align*}
 E_{\rm geom}&=e^{3s}\sum_\pm\int_\Sigma(t-KQQ')\1_{\widehat Z}\dd\omega,\\
 E_{\rm tr}&=\tfrac12\sum_\pm\int_0^{2\pi}|p^\pm(s,0,\vartheta)|^2\dd\vartheta,\\
 E_{\rm mix}&=\sum_\pm\int_\Sigma K\1_{\widehat P}p^\pm\,\partial_t p^\pm\dd\omega.
\end{align*}
We estimate the three terms separately. Since $Q=t+O(t^2)$ and $Q'=1+O(t)$ uniformly, and $K=1$ for $t\le1/2$, we have $|t-KQQ'|\le Ct^2$ there. The same bound holds on $t\ge1/2$ because $KQ Q'$ is bounded and $t^2\ge1/4$. Thus \eqref{eq:defect} yields
\[
 \|E_{\rm geom}\|_{L^1(0,L)}\le C\int_{\widehat Z}t^2\dd X\le C.
\]
For the trace term, $p^\pm(s,0,\vartheta)=\pm e^{s/2}w(e^s\cos\vartheta,e^s\sin\vartheta,0)$. Since $\dd x'/|x'|=e^s\dd s\dd\vartheta$, the trace estimate in \eqref{eq:defect} gives
\[
 \|E_{\rm tr}\|_{L^1(0,L)}\le C.
\]
Finally $0\le K\le1$ and $K=0$ outside $t<3/4$. By Cauchy--Schwarz, \eqref{eq:angularP}, and $\|p^\pm(s)\|_2\le Cg(s)$,
\begin{align*}
 \|E_{\rm mix}\|_{L^1(0,L)}
 &\le C\left(\int_0^L g(s)^2\dd s\right)^{1/2}
          \left(\sum_\pm\int_0^L\int_{\{t<3/4\}}
                  \1_{\widehat P}|\partial_t p^\pm|^2\dd\omega\dd s\right)^{1/2}\\
 &\le C\kappa^{-3/2},
\end{align*}
since $g\le\kappa^{-1}$ and $L<\pi/\kappa$. This proves \eqref{eq:radialdensity}. Multiplication by $f$ and integration gives \eqref{eq:quadratic}, including arbitrary bounded Borel tests.
\end{proof}

The preceding argument completes the meridian step: the Sobolev product rule, locality on measurable phase sets, the exact Jacobian and the three estimates in \eqref{eq:slice_residual}--\eqref{eq:radialdensity} are sufficient. In particular no regularity or graphical description of the free boundary is needed. The next lemma handles the change to the clipped logarithmic coordinate and normalization of the resulting measure.

\begin{lemma}[Pushforward and normalization]\label{lem:measuretransfer}
Let $j,h\in L^1(0,L)$ be nonnegative and let $T_0:(0,L)\to[0,\pi]$ be Borel. If $\sigma$ is a nonnegative finite measure on $[0,\pi]$, then
\[
 \|\sigma+(T_0)_\#(j\dd s)-(T_0)_\#(h\dd s)\|_{\rm TV}
 \le \sigma([0,\pi])+\|j-h\|_{L^1(0,L)}.
\]
If $\mathfrak m$ is a finite positive measure of mass $m>0$, $\eta$ is a probability measure and $a\ge0$, then
\[
 \left\|\frac{\mathfrak m}{m}-\eta\right\|_{\rm TV}
 \le\frac{2}{m}\|\mathfrak m-a\eta\|_{\rm TV}.
\]
\end{lemma}
\begin{proof}
For every Borel test $|\varphi|\le1$, its pullback $\varphi\circ T_0$ is measurable and bounded by one. The first claim follows by integrating the difference and taking the supremum. Testing $\mathfrak m-a\eta$ with the constant one gives $|m-a|\le\|\mathfrak m-a\eta\|_{\rm TV}$. The triangle inequality applied to $\mathfrak m-m\eta$ proves the second claim. The first argument permits atoms and does not require the map to be injective.
\end{proof}

\subsection{The probability law without a subsequence}
\begin{figure}[!t]
\centering
\includegraphics[width=.96\linewidth]{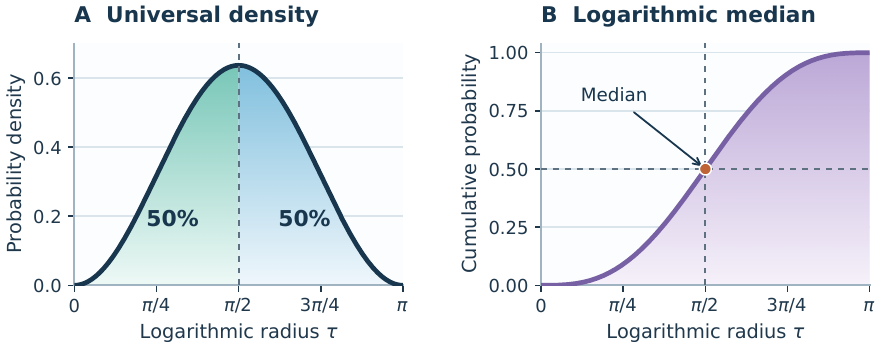}
\caption{The exact limiting probability density $(2/\pi)\sin^2\tau$ and its cumulative distribution $\mathcal P(\tau)=\tau/\pi-\sin(2\tau)/(2\pi)$. Both halves have probability $1/2$. The figure represents the limiting law, not sampled minimizers.}\label{fig:distribution}
\end{figure}

\begin{proof}[Proof of Theorem~\ref{thm:distribution}]
Let $\mathfrak m_\kappa=\kappa^3\rho^{-3}
(\tau_\alpha)_\#(t\1_{Z_\alpha}\dd X)$ in original coordinates.
Its mass $m_\kappa=\kappa^3\rho^{-3}I_\alpha$ satisfies
$c\le m_\kappa\le C$ by Lemma~\ref{lem:weighted}. Write $A_0=A(L/2)$, with $A$ as in Lemma~\ref{lem:quadratic}. Both $A$ and $A_0$ are bounded by \eqref{eq:transport}. Cauchy--Schwarz applied to
the difference of the two squares, followed by \eqref{eq:mid}, gives
\begin{equation}\label{eq:amid}
 |A(s)-A_0|\le C(1+m_L(s))^{-1/2}.
\end{equation}
Put $\Delta=\pi-\kappa L=\theta_\kappa+\arctan(2\kappa)=O(\kappa)$.
On the rescaled annulus the variable $\tau_\alpha$ is exactly
$\Delta+\kappa s$. The entire rescaled core $B_1$ contributes at most
$|B_1|\kappa^3$ to $\mathfrak m_\kappa$, including any mass sent to the
clipped endpoint $0$.

Apply Lemma~\ref{lem:measuretransfer} to the annular densities $\kappa^3j_\kappa$ and $\kappa^3g^2A$ with $T_0(s)=\Delta+\kappa s$ and let $\sigma$ be the scaled image of the core. By \eqref{eq:radialdensity} the resulting TV error is bounded by $C(\kappa^3+\kappa^{3/2})$. The approximating measure acts on a bounded Borel test $\varphi$ by $\kappa^3\int_0^L\varphi(\Delta+\kappa s)g^2 A(s)\dd s$.
By \eqref{eq:gsize} and \eqref{eq:amid}, replacing $A(s)$ by $A_0$
costs at most
\[
 C\kappa^3\int_0^L(1+m_L(s))^{3/2}\dd s
       \le C\kappa^3(1+L)^{5/2}\le C\sqrt{\kappa}.
\]
In the constant-amplitude integral change variable to
$\tau=\Delta+\kappa s$. Its density is then
$A_0\sin^2(\tau-\arctan(2\kappa))$ on $[\Delta,\pi]$. Its $L^1$
distance to $A_0\sin^2\tau$ on $[0,\pi]$ is $O(\kappa)$ by the
Lipschitz bound for the squared sine and the length of $[0,\Delta]$.
This comparison moves the density and is valid for discontinuous tests.
Consequently
\[
 \left|\int\varphi\dd\mathfrak m_\kappa-
                  A_0\int_0^\pi\varphi(\tau)\sin^2\tau\dd\tau\right|
       \le C\sqrt{\kappa}.
\]
With $\varphi=1$ this gives the separate mass estimate
\begin{equation}\label{eq:mass_normalization}
 |m_\kappa-\pi A_0/2|\le C\sqrt\kappa,\qquad A_0\ge c_0>0
\end{equation}
for sufficiently small $\kappa$, by $m_\kappa\ge c$. This conclusion does not use convergence of the normalized probability. Let $\eta=(2/\pi)\sin^2\tau\dd\tau$ be the limiting probability. Lemma~\ref{lem:measuretransfer} with $a=\pi A_0/2$ now gives
\[
 \left\|\frac{\mathfrak m_\kappa}{m_\kappa}-\eta\right\|_{\rm TV}
 \le\frac{2}{m_\kappa}\|\mathfrak m_\kappa-(\pi A_0/2)\eta\|_{\rm TV}
 \le C\sqrt\kappa.
\]
The denominator is uniformly positive; this proves \eqref{eq:distributionrate}. The error terms have separate orders: $O(\kappa^3)$ from the core, $O(\kappa^{3/2})$ from slicing, $O(\sqrt\kappa)$ from radial transport and $O(\kappa)$ from the shifted sine density. All estimates were for arbitrary bounded Borel tests and do not rely on any limiting subsequence.
\end{proof}

Figure~\ref{fig:distribution} depicts the limiting density and its cumulative distribution. This law concerns the first weighted moment $I_\alpha$, not the ordinary volume or the second weighted moment. Its median is a logarithmic rather than an arithmetic midpoint.

\subsection{The mass and the signs of the tail}
\begin{proposition}[Mass of a critical profile]\label{prop:mass}
Along each subsequence of Proposition~\ref{prop:compact} and
Lemma~\ref{lem:cap}, for continuous $\varphi$ on $[0,\pi]$,
\begin{equation}\label{eq:subseqmeasure}
 \kappa_j^3\int_{\widehat Z_{\kappa_j}\cap\mathcal D_{\kappa_j}}
       t\,\varphi(\kappa_j\log r)\dd X
 \ \longrightarrow\
 \pi(B_+^2+B_-^2)\int_0^\pi\varphi(q)\sin^2q\dd q .
\end{equation}
The coefficients $B_\pm$ are nonnegative and $B_+^2+B_-^2\ge c>0$.
\end{proposition}
\begin{proof}
In the proof write $\kappa=\kappa_j$. On each compact subinterval of
$0<q<\pi$, \eqref{eq:middle} and the uniform convergence of $F_\alpha$
give $P^\pm(q/\kappa)\to B_\pm$ in $L^2(\Sigma)$, uniformly in $q$.
Because $\int_\Sigma\chi\dd\omega=2\pi$, the corresponding angular
integrals of $\chi|P^\pm|^2$ tend to $2\pi B_\pm^2$. Apply
\eqref{eq:quadratic} with $f(s)=\varphi(\kappa s)$, multiply by
$\kappa^3$ and set $q=\kappa s$. The error is $O(\kappa^{3/2})$ for
each fixed test. The main term is
\[
 \tfrac12\sum_\pm\int_0^{\kappa L}\varphi(q)\sin^2(\theta_\kappa+q)
              \int_\Sigma\chi |P^\pm(q/\kappa)|^2\dd\omega\dd q .
\]
The integrands are bounded, $\kappa L\to\pi$ and $\theta_\kappa\to0$.
Dominated convergence gives \eqref{eq:subseqmeasure}. With $\varphi=1$,
the omitted core has scaled mass $O(\kappa^3)$, while the left-hand
mass including that core is $m_\kappa\ge c$. Thus \eqref{eq:coefI}
holds and at least one coefficient has magnitude bounded away from zero.

For the signs, suppose $B_\sigma<0$ for one hemisphere. On
$L/3\le s\le2L/3$ the above uniform convergence gives
$a^\sigma(s)/g(s)\to2\pi B_\sigma$ uniformly. For large $j$,
$a^\sigma(s)\le-cg(s)$ there. From $z^\sigma\ge0$ and
\eqref{eq:linear}, $d^\sigma(s)\le a^\sigma(s)$ a.e. Consequently
$\int_0^L |d^\sigma|^2\dd s\ge c\int_{L/3}^{2L/3}g^2\dd s
\ge c'\kappa^{-3}$. This contradicts \eqref{eq:linear}, proving the
sign assertion for both hemispheres.
\end{proof}
Together with Proposition~\ref{prop:compact} and Lemma~\ref{lem:cap},
this proves Theorem~\ref{thm:profile}.

\subsection{The ordinary volume}
\begin{lemma}[Uniform signed midpoint averages]\label{lem:midpositive}
There are $\eta>0$ and $\kappa_0>0$, depending only on the radial bounds, such that for every minimizer and $0<\kappa<\kappa_0$,
\begin{equation}\label{eq:outerchoice}
 \max_{\sigma\in\{+,-\}}\frac{a^\sigma(L/2)}{g(L/2)}\ge\eta .
\end{equation}
\end{lemma}
\begin{proof}
We give a direct quantitative argument, so that no uniformity is hidden in a subsequence extraction. Fix the connected spherical band $\mathcal C=\{1/4<t<7/8\}$ on each hemisphere, containing the support of $\chi$. On the nonzero phase the angular defect in Lemma~\ref{lem:linear} controls $|\nabla_\Sigma p^\sigma|^2$ in $\dd s\dd\omega$. On the zero phase the signed function is $e^{3s/2}Q(t)$; by locality its angular gradient has squared norm at most $C e^{3s}$. On $\mathcal C$ this is at most $C e^{3s}t^2$, which is integrable with a uniform bound by \eqref{eq:defect}. Since $F_\alpha$ and its derivative have uniform bounds, we obtain
\[
 \int_0^L\sum_\sigma\left(\|\nabla_\Sigma p^\sigma(s)\|_{L^2(\mathcal C)}^2
                         +|d^\sigma(s)|^2\right)\dd s\le C.
\]
Choose a common slice $s_0\in[L/3,2L/3]$ at which all slicing identities hold and the integrand is at most $6C/L\le C'\kappa$. On this interval $g\ge c/\kappa$ for sufficiently small $\kappa$. The fixed-band Poincar\'e inequality gives, with $c_\sigma$ the band average of $P^\sigma(s_0)=p^\sigma(s_0)/g(s_0)$,
\[
 \|P^\sigma(s_0)-c_\sigma\|_{L^2(\mathcal C)}\le C\kappa^{3/2}.
\]
The $c_\sigma$ are bounded by \eqref{eq:transport}. From $z^\sigma\ge0$ and \eqref{eq:linear}, $a^\sigma(s_0)\ge d^\sigma(s_0)$, so
\[
 2\pi c_\sigma=\frac{a^\sigma(s_0)}{g(s_0)}+O(\kappa^{3/2})
                 \ge-C\kappa^{3/2}.
\]
The independent mass estimate \eqref{eq:mass_normalization} and \eqref{eq:amid} imply $A(s_0)\ge c_0/2$ for small $\kappa$. The preceding band estimate yields
\[
 A(s_0)=\pi(c_+^2+c_-^2)+O(\kappa^{3/2}).
\]
Hence at least one $c_\sigma$ is bounded below by a positive constant, uniformly. Finally, $a^\sigma(s)/g(s)$ is a bounded linear functional of $V_\kappa(s)$, with norm bounded independently of $\kappa$ because $F_\alpha\ge c_F$. By \eqref{eq:mid} its value at $s_0$ differs from its midpoint value by $O(\sqrt\kappa)$. This proves \eqref{eq:outerchoice} after decreasing $\kappa_0$. Only the lower bound for $A_0$ in \eqref{eq:mass_normalization} is used here, not the full probability convergence statement.
\end{proof}

\begin{proposition}[Unweighted volume]\label{prop:volume}
For every sufficiently small $\kappa$ and every minimizer,
$|\widehat Z_\kappa|\asymp T_\kappa^{3/2}$, with uniform constants.
\end{proposition}
\begin{proof}
The zero-set volume in $B_1$ is bounded, as is its volume on $t\ge1/2$
by \eqref{eq:defect}. On $t<1/2$ use Lemma~\ref{lem:linear} and
$\dd X=e^{3s}\dd s\dd\omega$. This gives
\[
 |\widehat Z_\kappa|\le C+C\sum_\pm\int_0^L
                    e^{3s/2}\bigl(|a^\pm(s)|+|d^\pm(s)|\bigr)\dd s .
\]
Here $|a^\pm(s)|\le C(1+L-s)$, whose exponentially weighted integral
is $O(e^{3L/2})$. The corresponding $d^\pm$ term is bounded by
$\|d^\pm\|_2(\int_0^Le^{3s}\dd s)^{1/2}\le Ce^{3L/2}$.

For the lower bound, use the direct uniform midpoint estimate of Lemma~\ref{lem:midpositive}.
Choose the maximizing sign. The average $a^\sigma(s)/g(s)$ is a
linear functional of $V_\kappa(s)$ with uniformly bounded norm.
By \eqref{eq:mid} it is at least $\eta/2$ throughout the shell
$L-D-1\le s\le L-D$ if $D$ is a sufficiently large fixed number
and $\kappa$ is small enough. There $g(s)\ge c(1+D)$. The upper
comparison for $z^\sigma$ in Lemma~\ref{lem:linear} implies
\[
 |\widehat Z_\kappa|\ge c\int_{L-D-1}^{L-D}
                      e^{3s/2}(a^\sigma(s)-d^\sigma(s))\dd s .
\]
The $a^\sigma$ integral is at least
$c_1\eta(1+D)e^{3(L-D)/2}$ and the absolute $d^\sigma$ contribution
is at most $C_1e^{3(L-D)/2}$ by its uniform $L^2$ bound. Choose $D$
large enough that the first coefficient is at least twice the second.
We may also impose $R_+e^{-D}<R_-$. The resulting fixed shell then
lies inside $\Omega$ in physical coordinates and supplies at least
$c_D T^{3/2}$ of rescaled volume.
\end{proof}
Scaling back gives
\[
 |Z_\alpha|\asymp\rho^3T^{3/2}=R_+^{3/2}\rho^{3/2}
                      \asymp R_+^3 e^{-3\pi/(2\kappa)}.
\]
The exponent $3\pi/2$ comes from the linear slicing relation $z^\sigma=e^{-3s/2}(a^\sigma-d^\sigma)$, the volume Jacobian $e^{3s}$, and the logarithmic length $L=\pi/\kappa+O(1)$. In contrast, the gain and the second moment are controlled by the core volume $\rho^3$. For the terminal shell the fixed number $D$ depends only on the uniform positive midpoint bound, the error bound in Lemma~\ref{lem:linear}, and the ratio $R_+/R_-$. Therefore the constants in the final estimate cannot degenerate as $\kappa\downarrow0$.

This proves the remaining estimate of Theorem~\ref{thm:main}.

\section{Consequences and open questions}\label{sec:consequences}

\subsection{The physical parameter and convergence to the plane}
Inverting \eqref{eq:expansion} yields
\[
 \kappa=\frac{\sqrt{\alpha-\Lambda}}{2\sqrt{\Lambda G}}
                  \bigl(1+O(\alpha-\Lambda)\bigr),\qquad
 M_\Omega(\alpha)\asymp
       \exp\!\left(-\frac{6\pi\sqrt{\Lambda G}}{\sqrt{\alpha-\Lambda}}\right).
\]
The error in the reciprocal frequency contributes $O(\sqrt{\alpha-\Lambda})$
to the exponent. In particular
$\kappa\log M_\Omega(\alpha)\to-3\pi$ and
$\kappa\log |Z_\alpha|\to-3\pi/2$.
For general slope $a>0$, take boundary values $az$ and phase cost
$a^2/2+2\lambda t$. Division of $u$ by $a$ divides the energy by $a^2$
and gives $\alpha=2\lambda/a^2$. The critical value is therefore
$\lambda_c=a^2\Lambda/2$. For fixed $a$ the gain is comparable to
\[
 a^2\exp\!\left(-\frac{3\pi a\sqrt{2\Lambda G}}{\sqrt{\lambda-\lambda_c}}\right).
\]
Dilation of the spatial domain multiplies the energy and all three
phase volumes by the cube of the dilation factor if the boundary slope
is held fixed.

For a minimizer, \eqref{eq:relative} gives
\[
 \|\nabla(u_\alpha-H)\|_{L^2(\Omega)}^2
             =|Z_\alpha|+2\alpha I_\alpha-2M_\Omega(\alpha).
\]
The last two terms sum to the nonnegative Dirichlet integral on the
nonzero set. By \eqref{eq:orders}, $I_\alpha/|Z_\alpha|\to0$.
Consequently the ratio of the squared gradient norm to $|Z_\alpha|$
tends to one. Poincar\'e's inequality gives
$\|u_\alpha-H\|_{H^1(\Omega)}^2\asymp e^{-3\pi/(2\kappa)}$.

\subsection{Three scales of the zero phase}
\begin{figure}[!t]
\centering
\includegraphics[width=.88\linewidth]{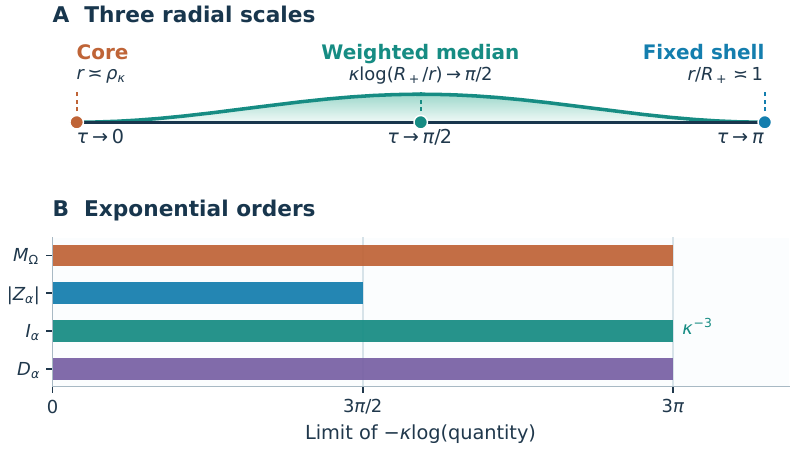}
\caption{(A) The core, logarithmic weighted median and a fixed physical shell have distinct limiting positions in the logarithmic coordinate. The squared-sine shading is the limiting weighted law. (B) The limits of the negative logarithms multiplied by $\kappa$ give the exponential orders in Theorem~\ref{thm:main}; the first weighted moment also has the algebraic factor $\kappa^{-3}$. These are theoretical rates, not numerical fits.}\label{fig:scales}
\end{figure}

The core $B_{\rho_\kappa}$ carries at least a fixed positive fraction of the second weighted moment. More precisely, Lemma~\ref{lem:defect} gives $\int_{\widehat Z\cap B_1}t\ge c$. Fix $a\in(0,1)$ small enough that $|B_a|\le c/2$. Because $0\le t\le1$, we obtain
\[
 \int_{\widehat Z\cap(B_1\setminus B_a)}t\ge c/2,\qquad
 \int_{\widehat Z\cap(B_1\setminus B_a)}t^2\ge\frac{c^2}{4|B_1|}.
\]
After scaling back and comparing with $D_\alpha\le C\rho_\kappa^3$, this shows that even the fixed-ratio shell $a\rho_\kappa<r<\rho_\kappa$ contains a positive fraction of $D_\alpha$, uniformly as $\kappa\downarrow0$. The angular
mean with respect to the first weighted moment is
\begin{equation}\label{eq:angle}
 \int t\dd\nu_\alpha=\frac{D_\alpha}{I_\alpha}\asymp\kappa^3.
\end{equation}
This is an integral statement about the inclination of the zero phase.
The limiting cumulative distribution of its logarithmic radius is
\[
 \mathcal P(q)=\frac{q}{\pi}-\frac{\sin(2q)}{2\pi},\qquad 0\le q\le\pi .
\]
A median radius $r_{\rm med}$ with $\nu_\alpha(B_{r_{\rm med}})=1/2$
exists since spheres have zero $\nu_\alpha$-mass. By
\eqref{eq:distributionrate} the distribution functions differ uniformly
by $O(\sqrt\kappa)$. First choose two fixed levels on either side of
$\pi/2$ to place every median in the interior logarithmic coordinate,
where there is no clipping. There the cumulative distribution at the
median is $1/2$. Since $\mathcal P'(\pi/2)=2/\pi$,
\begin{equation}\label{eq:median}
 \left|\kappa\log(R_+/r_{\rm med})-\frac{\pi}{2}\right|\le C\sqrt{\kappa}.
\end{equation}
Thus the second moment has mass at radius $\rho_\kappa$, the first
moment is distributed over a logarithmic interval, and the proof of
Proposition~\ref{prop:volume} finds unweighted volume of full order
already between the fixed physical radii $R_+e^{-D-1}$ and $R_+e^{-D}$.

The three scales can be summarized as in Figure~\ref{fig:scales}. In particular the radial median of the weighted distribution is not an estimate of the location of most of the unweighted volume. This distinction is useful when comparing models or designing a numerical test: a calculation that resolves only fixed macroscopic radii need not resolve the energy-scale core, whereas a computation restricted to the core misses most of $I_\alpha$.

\subsection{The scope of the conclusions}
The logarithm in \eqref{eq:tail} is a resonance at a repeated radial indicial root. Indeed, separating a harmonic function $r^\gamma F_\Lambda$ gives $\gamma(\gamma+1)=\mu_1(\Lambda)=-1/4$, or $(\gamma+1/2)^2=0$. The two radial modes are therefore $r^{-1/2}$ and $r^{-1/2}\log r$. Theorem~\ref{thm:profile} identifies a nonzero coefficient of the logarithmic mode in the actual nonlinear limit, in the stated spherical $L^2$ sense.

The existence of a critical profile with a logarithmic tail leaves open the selection of its amplitudes. For example, the dilates
$U_\ell(X)=\ell U_*(X/\ell)$, $\ell>0$, are global minimizers.
Equation~\eqref{eq:tail} multiplies their leading coefficients by
$\ell^{3/2}$. The distinct dilates therefore give distinct global
minimizers. Uniqueness of the concentration limit modulo symmetries
and dilations, a constant next term in its expansion, and a limiting prefactor for the energy are open here. Rotations around the $z$-axis and the sign-changing reflection $U(x',z)\mapsto -U(x',-z)$ also preserve the functional and the planar far field. We do not prove that these operations exhaust the possible profiles. At the fixed normalization \eqref{eq:scale}, distinct subsequences are not ruled out; neither is full-sequence convergence asserted. More precisely, for any sequence of minimizers approaching the threshold, the scalar $\kappa^3\rho^{-3}I_\alpha$ stays in a compact subinterval of $(0,\infty)$. Every cluster value equals $\pi^2(B_+^2+B_-^2)/2$ for a profile obtained along a further subsequence, by Theorem~\ref{thm:profile}. Conversely each such profile determines that scalar limit along its defining subsequence. Thus full convergence of the scalar along a given sequence is equivalent to equality of these sums of squares for all its subsequential profiles; it does not require uniqueness of the profiles themselves. We leave both the profile selection and the scalar selection questions open.

The power $1/2$ in \eqref{eq:distributionrate} comes from the weighted radial derivative bound. It quantifies convergence of the whole probability measure and gives the median error in \eqref{eq:median}; the qualitative median limit requires only weak convergence to the continuous law with a unique median. The construction of the critical limit and the mass identity in Theorem~\ref{thm:profile} use compactness, radial transport and the quadratic slicing identity directly, not the quantitative probability estimate. There is also a lower bound for the particular
coordinate \eqref{eq:tau}. Choose $R_0<R_+$ with
$\overline\Omega\subset B_{R_0}$ and put $a_0=\log(R_+/R_0)>0$.
The pushforward gives zero mass to $(\pi-a_0\kappa,\pi]$ for small
$\kappa$, whereas the squared-sine law assigns it
\[
 \frac{2}{\pi}\int_0^{a_0\kappa}\sin^2q\dd q
       =\frac{2a_0^3}{3\pi}\kappa^3+O(\kappa^5).
\]
Its indicator is an admissible test. The gap between this
normalization-dependent bound and \eqref{eq:distributionrate} leaves
the optimal rate undetermined.

\subsection{Higher-dimensional outlook}
The special role of dimension three can be seen already in the linear comparison problem. In $\R^n_+$ with $n\ge3$, let $d=(n-2)/2$, $s=\log r$, $Y=r^d v$, and let $\Sigma_n$ be the upper unit hemisphere. For smooth compactly supported test functions, write $\calQ^{(n)}_\alpha(v)=\int_{\R^n_+}|\nabla v|^2\dd X-\alpha\int_{\R^{n-1}}|v(x',0)|^2/|x'|\dd x'$. The same computation as in Lemma~\ref{lem:cylform} gives
\[
 \calQ^{(n)}_\alpha(v)=\int_\R\left\{\int_{\Sigma_n}
 (|Y_s|^2+|\nabla_{\Sigma_n}Y|^2+d^2Y^2)\dd\omega
 -\alpha\int_{\partial\Sigma_n}Y^2\dd\ell\right\}\dd s.
\]
Here the radial Jacobian is $r^n\dd s\dd\omega$, and the trace weight is still $|x'|^{-1}$. The borderline angular eigenvalue is $-d^2$. Equivalently, the sharp linear trace constant is the half-space Kato constant (see \cite[Eq.~(3)]{AFV})
\[
 \Lambda_n=2\frac{\Gamma(n/4)^2}{\Gamma((n-2)/4)^2}.
\]
The meridian equation and measure become
\begin{gather*}
 (1-t^2)F''-(n-1)tF'+\mu F=0,\qquad -F'(0)=\alpha F(0),\\
 \dd\omega=(1-t^2)^{(n-3)/2}\dd t\dd\omega',
 \qquad \omega'\in\Sph^{n-2}.
\end{gather*}
In particular the angular measure is no longer simply $\dd t\dd\vartheta$ when $n\ne3$.

A useful indication of the nonlinear difficulty is the endpoint square completion. At the linear threshold, let $q=-F'/F\ge0$, $S=(1-t^2)q$ and $A=-\nabla\log(r^{-d}F(t))$. The angular equation yields
\[
 S'=(1-t^2)q^2+(n-3)tq-d^2\ge-d^2.
\]
Consequently the elementary bound used in Lemma~\ref{lem:angular} gives, with $b=d$,
\[
 2zA_n+z^2|A|^2-2\Lambda_nt\ge d(2-d)t^2.
\]
This recovers $3t^2/4$ for $n=3$. The displayed lower bound is positive for $3\le n\le5$, but it alone gives no positive multiple of $t^2$ for $n\ge6$. This is a limitation of that elementary estimate, not a claim that the actual remainder is negative or that the nonlinear threshold fails in higher dimensions. Extending the full concentration theory would also require dimension-dependent deformation and weighted meridian estimates. Both the comparison constants and the radial Jacobian exponent may depend on $n$. We make no higher-dimensional nonlinear threshold, opening-rate or distribution claim here; the proved results concern dimension three.

\section*{Use of generative AI}
OpenAI's ChatGPT was used in formulating the research plan, exploring
possible proof strategies, generating candidate arguments and symbolic
calculations, and drafting and revising the manuscript. The model used in a preceding
revision was recorded as GPT-6.2. Model
versions for the earlier stages were not recorded systematically.
Assistance extended to the Robin eigenvalue calculation and its
expansion, the choice of calibration and its boundary fluxes, the
opening deformation and estimates of its nonlinear errors, the
compactness and transport arguments, the identification of the angular
tail, and the meridian identities used to obtain the concentration law.

For this revision ChatGPT also assisted in checking signs, normalizations,
limit passages and the dependence of constants, deriving the matching
bound for the second weighted moment, comparing the arguments with
published papers and preprints, and rewriting the statements, proofs
and exposition. The record does not support a line-by-line attribution
of individual proof ideas. The work is theoretical and uses no
experimental data. In the present revision, ChatGPT (GPT-6.2) also assisted with the strictness, uniformity and Sobolev slicing arguments and with the direct midpoint estimate. In the subsequent revision ChatGPT also assisted in expanding the trace, convexity, phase-shift, measure-transfer and subsequential selection arguments and in redesigning the figures. In this further revision ChatGPT also assisted in separating the three quadratic-slicing errors, checking the dimensional comparison and redesigning all six figures. The illustrations are programmatically drawn diagrams and vector plots of specified mathematical functions, with high-resolution clipped gradient fills for visual clarity. The admissible interior opening is a schematic competitor, explicitly labeled as such, and is not numerical evidence. The author is
responsible for the mathematical claims, the attribution of prior work
and the content of the manuscript.

\section*{Acknowledgements}
The author thanks Sharif University of Technology for providing the
academic environment in which this work was developed.
\section*{Funding}
This research received no specific grant from any funding agency in
the public, commercial or not-for-profit sectors.
\section*{Data availability}
No datasets were generated or analyzed in this theoretical study.
\section*{Declaration of competing interest}
The author declares no known competing financial interests or personal
relationships that could have appeared to influence this work.

\end{document}